\documentclass[preprint,12pt]{elsarticle}
\journal{Linear Algebra and its Applications}
\usepackage{graphicx}
\usepackage{tikz}
\usepackage{pgfplots}
\pgfplotsset{compat=1.16}
\definecolor{oiBlue}{HTML}{0072B2}
\definecolor{oiOrange}{HTML}{E69F00}
\usepackage{amsmath}
\usepackage{amsfonts}
\usepackage{amssymb}
\usetikzlibrary{fit}
\usepackage{subcaption}
\usepackage{multicol}
\usepackage{multirow}
\usepackage{algorithm}
\usepackage{algorithmic}
\usepackage{amsopn}
\usepackage{hyperref}
\usepackage{xspace}
\newcommand{\bracket}[1]{\langle #1 \rangle}

\newcommand{\superfast}{\textit{superfast}\xspace}

\begin{document}

\begin{frontmatter}

\title{Linear-Span Toeplitz-Solving Algorithms}

\author[csu]{William Scarbro}
\ead{william.scarbro@rams.colostate.edu}
\author[csu]{Sanjay Rajopadhye}
\address[csu]{Computer Science Department, Colorado State University, Fort Collins, CO, USA}

\begin{abstract}
Toeplitz systems, characterized by matrices with uniform diagonals, arise in signal processing, time series analysis, and other numerical linear algebra settings. The Durbin and Levinson algorithms solve important Toeplitz systems using $\Theta(N^2)$ arithmetic operations, but their usual formulations have span $\Theta(N \log N)$ because each recursion step contains inner products. Linear-span Toeplitz solvers are already known through Schur, Bareiss, and hybrid Schur-Levinson formulations. This paper gives lower-work specializations of that recurrence-based strategy for the Durbin and Levinson recurrences, and extends the same shifted-reduction construction to the split and two-step (double-split) Durbin and Levinson recurrences. Relative to the Schur-Levinson hybrid, the proposed linear-span Durbin algorithm reduces multiplications by about $57\%$, while the split and two-step split Durbin variants reduce them by about $79\%$ and $71\%$. For the general Levinson problem, the proposed linear-span Levinson algorithm reduces multiplications by about $29\%$, while the split Levinson and two-step even--odd split Levinson variants reduce them by about $57\%$ and $36\%$. Stability experiments indicate that these transformations preserve the numerical stability of the recurrences they specialize.
\end{abstract}


\end{frontmatter}

\section{Introduction}

Toeplitz matrices, defined by uniform values along each diagonal, arise naturally in domains such as signal processing, time series analysis, and control systems. Efficiently solving linear systems involving Toeplitz matrices is crucial due to their widespread occurrence in these practical problems~\cite{toeplitzbook}. Classical direct methods for Toeplitz systems include the Levinson-Durbin family, Trench inversion, formulas based on Gohberg-Semencul representations, Schur/Bareiss methods, and later displacement-structure extensions~\cite{Levinson1947,Durbin1960,Trench1964,GohbergSemencul1972,Bareiss1969,KailathChun1994}.

The Durbin and Levinson algorithms, introduced in the mid-20th century, have been pivotal in this context. Levinson’s recursion, proposed in 1947~\cite{Levinson1947}, solves Toeplitz systems with computational complexity $\Theta(N^2)$—a significant improvement over Gaussian elimination, which requires $\Theta(N^3)$ operations. Durbin later refined this algorithm in 1960 for special cases of Levinson's problem~\cite{Durbin1960} such as the Yule-Walker equations~\cite{yule1927,walker1931}.

Although \superfast algorithms achieve asymptotic complexities approaching $O(N \log^2 N)$~\cite{superfast}, including approaches connected with triangular Toeplitz inversion and polynomial computations~\cite{Bini1984,BiniPan1985}, Durbin-Levinson methods are widely used for small and medium sized systems~\cite{Brent1991}. This preference is due to their relative simplicity and lower overhead, which often result in better performance for smaller matrices. In addition, although neither the Levinson nor \superfast methods are generally stable, better stability guarantees exist for the Levinson approach~\cite{levinson_stability}. 

Many variants of the Durbin and Levinson algorithms, such as the split and double-split techniques~\cite{splitlevinson,Heinig-Rost}, focus on decreasing the absolute number of operations~\cite{Melman2001}. However, on modern architectures which offer a high degree of parallelism, performance depends more strongly on minimizing \textit{span}---the longest chain of dependent operations. The standard Durbin and Levinson algorithms contain series of inner products that introduce sequential dependencies, yielding span $\Theta(N \log N)$, limiting parallel scalability, and wasting resources as processors sit idle but consuming energy.

Earlier work addressed this limitation through a Schur-Levinson Hybrid (SLH): Heinig and Rost~\cite{Heinig-Rost} combine Levinson-style solution updates with recurrence relations derived from Schur’s algorithm for Toeplitz factorization~\cite{Schur17}, replacing the inner-product reductions that cause logarithmic span at each level. More broadly, Schur and Bareiss based systolic algorithms already show that Toeplitz systems can be solved with linear parallel time on linear processor arrays~\cite{Bareiss1969,BrentSystolic,Brent1991}. The SLH algorithm provides a baseline for both the Durbin/Yule-Walker specialization and the general Levinson problem. The question addressed here is whether the SLH construction can be specialized to the Durbin and Levinson formulations with fewer arithmetic operations.

In this paper, we show that this Schur-Levinson hybrid contains redundant computation when applied to the Durbin and Levinson problems. Using a shifted-reduction strategy similar to Schur's method, but adapting the maintained state to the particular recurrence being solved, leads to improved operation counts while maintaining $\Theta(N)$ span. For Durbin's specialization, including the Yule-Walker equations, the proposed linear-span Durbin algorithm (LS-D) reduces multiplications by about $57\%$ relative to the Schur-Levinson hybrid baseline. Applying the same construction to the split and two-step split Durbin recurrences gives LS-SD and LS-TSD, which reduce multiplications by about $79\%$ and $71\%$, respectively. For the general Levinson problem, the linear-span Levinson algorithm (LS-L) reduces multiplications by about $29\%$, and the split Levinson and two-step even--odd split Levinson variants, LS-SL and LS-TSEOSL, reduce them by about $57\%$ and $36\%$. The Levinson-family reductions increase addition counts in some cases, a tradeoff that can be advantageous on hardware where multiplication is significantly more expensive. The two-step case is instructive: applying the transform only to the symmetric split state forces extra parity work, but carrying the nonsymmetric Durbin output directly, and using Melman's~\cite{Melman2001,two-step-even-odd} centered even--odd Levinson state for the general right-hand side, gives linear-span two-step algorithms. For Levinson, the centered right-hand-side chains are where the two-step method's multiplication savings reside, but reconstructing the nonsymmetric solution still requires the opposite Durbin parity state. The operation counts in these comparisons are simple enough in principle to compute from the recurrences, but the bookkeeping is error-prone for transformed two-step states, so we verify the reported coefficients mechanically. In addition, the key shifted-reduction recurrences for all six proposed LS algorithms are formalized in Agda, giving a machine-checked account of the algebraic transformations used to replace inner products by recurrence updates.

Because Toeplitz solvers are often chosen as much for numerical behavior as for operation count, we also evaluate the stability of the proposed transformations. Following Melman's numerical comparison of Levinson-type methods~\cite{two-step-even-odd}, these experiments use the Kac--Murdock--Szeg\H{o} (KMS)~\cite{KMS}, uniform-random, and Cybenko--Van Loan (CVL)~\cite{CVL} matrix families. The purpose of this evaluation is not to prove backward stability, but to determine whether replacing each inner-product reduction by a shifted recurrence changes the empirical accuracy of the underlying Durbin, Levinson, split, or two-step recurrence. On these families, the linear-span variants track the residual behavior of the recurrences they specialize: the base linear-span Durbin and Levinson algorithms are essentially indistinguishable from the classical base recurrences, while the split and two-step linear-span variants inherit the modest accuracy loss already present in the corresponding split and two-step methods. Thus the main numerical conclusion is that the shifted-reduction transformation changes span and arithmetic constants without introducing a separate stability penalty in these experiments.

The rest of the paper is organized as follows. Section~\ref{sec:preliminaries} fixes notation and describes the mechanical checks used for operation counts and Agda recurrence formalization. Sections~\ref{sec:durbin_family} and~\ref{sec:levinson_family} present the Durbin and Levinson families, respectively, including the classical recurrences, their linear-span shifted-reduction forms, and the split and two-step variants. Section~\ref{sec:complexity_summary} summarizes the resulting work and span comparisons. Section~\ref{sec:evaluation} reports the stability experiments. The paper then discusses related work, future directions, and conclusions.

\subsection{Preliminaries}
\label{sec:preliminaries}
A real symmetric Toeplitz matrix $T_N$ is defined from a vector $t$ as follows.

\begin{equation}
\label{eq:toe_def}
T_N = \left(
    \begin{array}{c c c c c}
        t_{0} & t_{1} & t_{2} & ... & t_{N-1} \\
        t_{1} & t_{0} & t_{1} & ... & t_{N-2} \\
        t_{2} & t_{1} & t_{0} & ... & t_{N-3} \\
        ... & ... & ... & ... & ... \\
        t_{N-1} & t_{N-2} & t_{N-3} & ... & t_{0} \\

    \end{array}
    \right) 
\end{equation}

Throughout the paper, vectors are indexed from zero. Define the matrix $J$ to contain ones along the anti-diagonal and zeros elsewhere. Multiplying by $J$ reverses a vector: if $v\in\mathbb{R}^k$, then $(Jv)_i=v_{k-1-i}$. The notation $\bracket{v,u}$ represents the inner product between two vectors $u$ and $v$.

Several algorithms below use shifted copies of the Toeplitz column. For $q\geq0$, define
\[
    \rho_k^{(q)}=(t_{1+q},t_{2+q},\ldots,t_{k+q})^T\in\mathbb{R}^k .
\]
Thus $\rho_k^{(0)}=\rho_k$, and increasing $q$ shifts the Toeplitz coefficients used in the inner product. The shifted-reduction variables introduced later store inner products with these vectors for many values of $q$; this extra index is what lets the algorithms update a whole family of future inner products by recurrence rather than recomputing each one from scratch.

Computational complexity (also called the work of the algorithm) and span are the key metrics used to compare the performance of algorithms in this work. Computational complexity refers to the total number of arithmetic operations required to evaluate an algorithm. We distinguish between multiplications (M) and additions or subtractions (A), since these operations have different costs in terms of time, energy, and circuit depth. Since all algorithms considered have a work complexity of $\Theta(N^2)$, and the highest-order term dominates the execution time for most input sizes, we compare algorithm complexity using the coefficient of the $N^2$ term.

To evaluate the potential for parallel execution, we also consider the span of each algorithm; a concept introduced by Brent~\cite{Span}. The span of an algorithm is defined as the length of the longest chain of dependent operations in the algorithm’s expression graph, formally a directed acyclic graph, where nodes represent atomic computations and edges represent data dependencies. Span reflects the minimum number of sequential steps required to execute the algorithm assuming unlimited parallelism; although $O(N)$ processors will suffice in the cases we consider. In this model, each atomic operation is assumed to require a constant number of timesteps, so we only estimate span to within a constant multiplicative factor.

By analyzing both computational complexity and span, we capture not only the total work required but also the potential for parallel acceleration, a critical consideration for high-performance and energy-efficient computing.

Both the problems and algorithms presented in this work may be generalized to asymmetric and complex Toeplitz systems. We restrict our study to the real, symmetric cases for ease of presentation and because the generalized algorithms for asymmetric and complex cases are a direct extension of the real, symmetric methods~\cite{Melman2001}.\footnote{However, it is worth noting that relative algorithm complexity changes significantly as a result of this extension.}

\subsection{Measuring operation counts}
\label{sec:op_counting}
The leading $N^2$ work coefficients reported throughout this paper can be computed directly from the displayed recurrences by counting the arithmetic performed at each level. We nevertheless verify these counts mechanically, because the hand bookkeeping is easy to get wrong once shifted-reduction families and two-step parity states are introduced. Each arithmetic operation is tallied by an instrumented numeric type that pools additions and subtractions as $A$, counts multiplications as $M$, and tracks divisions separately as $D$; since every algorithm considered performs only $O(N)$ divisions, $D$ never contributes to the $N^2$ term. For each algorithm we run the instrumented implementation over $N=8,\ldots,48$, fit the measured count to $c_2N^2+c_1N+c_0$ by least squares, and report the leading coefficient $c_2$. The accompanying artifact~\cite{ScarbroRajopadhye2026Artifact} contains the operation-count scripts and the recurrence implementations needed for these measurements.

The algebraic recurrence identities used by the six proposed LS algorithms are also checked separately in the artifact's Agda development. Agda is a dependently typed functional programming language that doubles as a proof assistant: a mathematical statement is expressed as a type, a proof is a program inhabiting that type, and Agda's type-checker mechanically verifies that the proof is complete and correct. Here it lets us state each shifted-reduction identity as a type and have the type-checker confirm the algebraic manipulation, rather than relying on hand derivation alone. These proofs formalize the finite-sum index manipulations behind the shifted-reduction updates for LS-D, LS-L, LS-SD, LS-SL, LS-TSD, and LS-TSEOSL, verifying that the displayed recurrence transformations preserve the corresponding symbolic inner-product quantities under the stated recurrence assumptions. Numerical stability is evaluated separately in Section~\ref{sec:evaluation}.


\section{The Durbin Family}
\label{sec:durbin_family}
We first treat the Durbin (Yule-Walker) problem. We present the classical recurrence, its linear-span modification, and then the split and two-step variants, introducing each prior recurrence before its shifted-reduction modification. Throughout, the prior linear-span baseline for this family is the Schur-Levinson hybrid of Section~\ref{sec:hybrid}, a general linear-span Toeplitz/Levinson-Schur construction.

\subsection{Durbin's Algorithm}
\label{sec:durb}

The Durbin problem is a restricted instance of the Toeplitz system problem that frequently arises in time-series analysis~\cite{MIT2006}. We begin by choosing a positive integer $N$ and a coefficient vector $t\in\mathbb{R}^{N+1}$. Using these values we define a Toeplitz matrix $T_N$ by eq.~\eqref{eq:toe_def} and define the vector $\rho_N=\rho_N^{(0)}$ as follows.

\begin{equation*}
\rho_N = \left(
    \begin{array}{l}
        t_1\\
        t_2\\
        ...\\
        t_N
    \end{array}
    \right)
\end{equation*}
The Durbin specialization of the Toeplitz system problem asks us to find $y_N\in\mathbb{R}^{N}$ such that
\begin{equation}
    \label{eq:durbin_system}
    T_N y_N = - \rho_N.
\end{equation}
This problem formulation is often called the Yule-Walker equations~\cite{yule1927,walker1931}.  There are several other variants of this problem~\cite{Durbin1960}, however, each can be reduced to this common form in $O(N)$ work and may therefore use a common algorithm with only minor loss in efficiency.

\subsubsection{Durbin's Solution}
 The textbook solution to this problem~\cite{Durbin1960,MIT2006} defines intermediate variables $y_k$ and $\gamma_k$. The solution incrementally finds the values of $y_k$ so that for all $k$, $T_ky_k = - \rho_k$. The values of $y_k$ as well as the intermediate scalar variables $\gamma_k$ and $\beta_k$ are calculated using the following equations.

\begin{align}
    \label{eq:beta_def}
    \beta_{k} &= (1-\gamma_{k-1}^2)\beta_{k-1} \\
    \label{eq:gamma_def}
    \gamma_k &= -\frac{t_{k+1} + \bracket{ J\rho_k,y_k } }{t_{0} + \beta_k} \\
    \label{eq:y_rec}
    y_{k,i} &= \begin{cases}
        -t_1 / t_0, & k=1, \\
        y_{k-1,i} + \gamma_{k-1} y_{k-1,k-2-i}, & i<k-1, \\
        \gamma_{k-1}, & i=k-1.
    \end{cases}
\end{align}

These equations can be read as a recursion that extends the solution from size $k-1$ to size $k$: the scalar $\gamma_{k-1}$ supplies the new last entry, and the earlier entries are corrected by a reversed copy of the previous solution. This correction preserves the invariant $T_ky_k=-\rho_k$ at each level.

\begin{algorithm}
\caption{Durbin recursion for the Yule-Walker system}
\label{alg:durbin}
\begin{algorithmic}[1]
\STATE set $y_{1,0}\gets -t_1/t_0$ and $\beta_1\gets\bracket{\rho_1,y_1}=-t_1^2/t_0$
\FOR{$k=1,\ldots,N-1$}
    \STATE compute $\gamma_k$ from~\eqref{eq:gamma_def}
    \FOR{$i=0,\ldots,k-1$}
        \STATE update $y_{k+1,i}$ from~\eqref{eq:y_rec}
    \ENDFOR
    \STATE update $\beta_{k+1}$ from~\eqref{eq:beta_def}
\ENDFOR
\end{algorithmic}
\end{algorithm}

\subsubsection{Implementing Durbin's algorithm}

In eq.\eqref{eq:y_rec}, the computation of $y$ can be parallelized using the wavefront ~\cite{karp-miller-winograd, lamport-74} schedule $t(k,i)=k$ where the function $t$ assigns timestamps to the evaluation of values of $y$. While computing $y$ may be done efficiently in parallel, the computation of $\gamma$~\eqref{eq:gamma_def} poses a bottleneck to parallelization. Specifically, the definition of variable $\gamma_k$ in eq.~\eqref{eq:gamma_def} resists efficient parallelization because the products $\bracket{\rho_k,y_k}$ and $\bracket{J\rho_k,y_k}$ both require evaluating an expression tree of height $\log N $. As a result, implementing these equations directly produces a program with total work $\Theta(N^2)$ and span $\Theta(N\log N)$. This can be seen in Table~\ref{tbl:work-span-calc} which provides the span as well as the number of operations of each type (M or A) required to compute each variable of the algorithm.

\begin{table}
    \centering
    \begin{tabular}{r | l l l}
         & M & A & Span \\
         \hline
         y & $N^2/2$ & $N^2/2$ & $\Theta(N)$  \\
         $\gamma$ & $N^2/2$ & $N^2/2$ & $\Theta(N\log N)$ \\
         \hline
         Total & $N^2$ & $N^2$ &  $\Theta(N\log N)$ \\
    \end{tabular}
    \caption{Work and Span Durbin's Algorithm     \label{tbl:work-span-calc}}
\end{table}

\subsection{Linear-Span Durbin Algorithm}
\label{sec:ls_durbin}
We present a method for solving the Durbin problem in linear span using an algorithm similar to the formulation of Schur-Levinson Hybrid. By specializing the hybrid approach to the Durbin problem, the proposed method provides significant gains when solving the Yule-Walker equations.

We begin by defining two families of shifted inner products, $Y^+$ and $Y^-$. The value with $q=0$ is the inner product needed by the Durbin scalar update, while the values with $q>0$ are auxiliary quantities needed to update the next level without a new reduction. These variables play the same role for the Durbin recurrence that the variables $V^\pm$ play in the Schur-Levinson hybrid (Section~\ref{sec:hybrid}).

\begin{align}
    Y^+_{k,q} &= \bracket{\rho^{(q)}_k,y_k} \\
    Y^-_{k,q} &= \bracket{J\rho^{(q)}_k,y_k}
\end{align}
As with the hybrid's $V^\pm$, the variables $Y^\pm$ may be computed using mutually-recursive recurrence relations. The derivation in~\ref{app:durb_derivation} gives these recurrence relations.

\begin{align}
    \label{eq:Yplus_rec}
    Y^+_{k,q} &= Y^+_{k-1,q} + \gamma_{k-1}\left(t_{k+q} + Y^-_{k-1,q}\right)~ \forall q\in [0..k]\\
    \label{eq:Yminus_rec}
    Y^-_{k,q} &= Y^-_{k-1,q+1} + \gamma_{k-1}\left(t_{1+q} + Y^+_{k-1,q+1}\right) ~ \forall q\in [0..k]
\end{align}

Each recurrence uses only the preceding $k$-level and a constant number of nearby $q$-values. Therefore the final values $Y^\pm_{N,0}$ depend on a triangular grid of earlier shifted products, not on a length-$N$ inner product at every level. The base values $Y^\pm_{1,q}$ for $q=0,\ldots,N-1$ are length-one products, so they can be initialized with constant span per entry.
Eqns.~\eqref{eq:Yplus_rec} and~\eqref{eq:Yminus_rec} then allow us to compute $Y^\pm$ in linear span, and thereby compute $\gamma_k$ in linear span by modifying eq.~\eqref{eq:gamma_def}.

\begin{align}
    \label{eq:gamma_def_ls}
    \gamma_k &= -\frac{t_{k+1} + Y^-_{k,0}}{t_0 + Y^+_{k,0}}
\end{align}
Combining~\eqref{eq:Yplus_rec}--\eqref{eq:gamma_def_ls} with~\eqref{eq:y_rec} solves Durbin's problem in linear span.

\begin{algorithm}
\caption{Linear-span Durbin recursion}
\label{alg:ls_durbin}
\begin{algorithmic}[1]
\STATE set $y_{1,0}\gets -t_1/t_0$
\STATE set $Y^+_{1,q}\gets t_{1+q}y_{1,0}$ and $Y^-_{1,q}\gets t_{1+q}y_{1,0}$ for $q=0,\ldots,N-1$
\FOR{$k=1,\ldots,N-1$}
    \STATE compute $\gamma_k$ from~\eqref{eq:gamma_def_ls}
    \STATE \textbf{in parallel for} $q=0,\ldots,N-k-1$
        \STATE \quad compute $Y^+_{k+1,q}$ and $Y^-_{k+1,q}$ from~\eqref{eq:Yplus_rec}--\eqref{eq:Yminus_rec}
    \STATE \textbf{in parallel for} $i=0,\ldots,k-1$
        \STATE \quad compute $y_{k+1,i}$ from~\eqref{eq:y_rec}
\ENDFOR
\STATE \textbf{return} $y_N$
\end{algorithmic}
\end{algorithm}

\subsubsection{Implementation}

The linear-span solution to the Durbin problem requires the evaluation of eqns.~\eqref{eq:Yplus_rec} and~\eqref{eq:Yminus_rec} over a triangular domain of size $N^2/2$. Points with the same value of $k$ are independent once level $k-1$ is known, so the dependencies in this domain admit the wavefront schedule $t(k,q)=k$~\cite{karp-miller-winograd, lamport-74}. The wavefront schedule has span $\Theta(N)$, producing an algorithm with total span $\Theta(N)$ as summarized in Table~\ref{tab:ls_durb}. This table also gives the work complexity for solving the Durbin problem in this way. While the total work complexity is increased over the standard Durbin algorithm, the reduced span makes the work complexity of these two algorithms incomparable in a parallel computation context. When compared against an algorithm with equivalent span, the Schur-Levinson Hybrid, the work complexity of the proposed algorithm represents a significant improvement: modestly reducing the number of additions and subtractions, while halving the number of multiplications.

\begin{table}
    \centering
    \begin{tabular}{r | l l l}
         & M & A & Span \\
         \hline
         $Y$ & $N^2$ & $2N^2$ & $\Theta(N)$ \\
         y & $N^2/2$ & $N^2/2$ & $\Theta(N)$ \\
         \hline
         Total & $3N^2/2$ & $5N^2/2$ & $\Theta(N)$ \\
    \end{tabular}
    \caption{Work and Span of Linear-Span Durbin Algorithm  \label{tab:ls_durb}}
\end{table}

\subsection{Split Durbin}

The split Durbin algorithm is the Durbin specialization of the split Levinson method~\cite{splitlevinson,Melman2001}. It constructs the symmetric vector
\begin{equation}
    u^{(k)} = y^{(k)} + J y^{(k)}.
\end{equation}
In the standard split recurrence, the scalar update can be written as
\begin{equation}
    \label{eq:split_gamma}
    \gamma_k =
    \frac{t_0 + \bracket{\rho_{k-1},u^{(k-1)}} + t_k}
         {t_0 + \bracket{\rho_{k-2},u^{(k-2)}} + t_{k-1}},
\end{equation}
and the symmetric update is
\begin{align}
    \label{eq:split_u_boundary}
    u^{(k)}_0 = u^{(k)}_{k-1}
        &= u^{(k-1)}_0-\gamma_k+1
         = u^{(k-1)}_{k-2}-\gamma_k+1, \\
    \label{eq:split_u_interior}
    u^{(k)}_j
        &= u^{(k-1)}_j+u^{(k-1)}_{j-1}
           -\gamma_k u^{(k-2)}_{j-1},
           \qquad 1\leq j\leq k-2 .
\end{align}
Only half of $u^{(k)}$ needs to be stored because it is symmetric. The update therefore reduces the vector work relative to the standard Durbin recurrence, but the inner products in~\eqref{eq:split_gamma} still require logarithmic reduction span.

\subsection{Linear-Span Split Durbin}

The linear-span split Durbin modification replaces the inner products in~\eqref{eq:split_gamma} with shifted reduction quantities. Define
\begin{equation}
    \label{eq:U_split_def}
    U_{k,q} = \sum_{i=0}^{k-1} t_{1+i+q} u^{(k)}_i.
\end{equation}
Then $U_{k,0}$ is the inner product required by~\eqref{eq:split_gamma}. Using the split Durbin update~\eqref{eq:split_u_boundary}--\eqref{eq:split_u_interior}, the shifted products satisfy the recurrence derived in \ref{app:split_durbin_derivation}:
\begin{equation}
    \label{eq:U_split_rec}
    U_{k,q}
    =
    U_{k-1,q} + U_{k-1,q+1}
    - \gamma_k U_{k-2,q+1}
    + (t_{1+q}+t_{k+q})(1-\gamma_k).
\end{equation}
Equivalently, this can be evaluated as
\begin{equation}
    U_{k,q}
    =
    U_{k-1,q} + U_{k-1,q+1} + t_{1+q}+t_{k+q}
    - \gamma_k\left(t_{1+q}+t_{k+q}+U_{k-2,q+1}\right).
\end{equation}
Substituting $U_{k-1,0}$ and $U_{k-2,0}$ into~\eqref{eq:split_gamma} removes the direct inner products. The measured leading work of this and every other linear-span algorithm is collected in the master comparison of Table~\ref{tab:master_complexity} (Section~\ref{sec:complexity_summary}).

\subsection{Two-Step Split Durbin}
\label{sec:two_step_durbin}

The split recurrences above can be pushed one step further. The two-step, or double-split, variant advances the recursion index $k$ by two at a time, eliminating the intermediate level of the opposite parity and replacing each pair of single-step coefficients by one composite step-two pair~\cite{Melman2001,two-step-even-odd}. A \emph{parity chain} ending at a target level $L$ is the subsequence
\[
    p,\;p+2,\;p+4,\;\ldots,\;L,
    \qquad p\equiv L \pmod 2,\quad p\in\{0,1\}.
\]
Thus all levels on the chain have the same parity as $L$, and the two-step update from level $k-2$ to level $k$ also uses the previous same-parity level $k-4$. Under the same convention used above ($\rho$ positive, $T_N y=-\rho_N$, $u^{(k)}=y^{(k)}+Jy^{(k)}$), the symmetric vector update at fixed step-two coefficients $c_k,e_k$ is
\begin{equation}
\label{eq:ts_u}
  u^{(k)}_i =
  \begin{cases}
    u^{(k-2)}_0 + c_k, & i=0,\\[2pt]
    u^{(k-2)}_1 + c_k\,u^{(k-2)}_0 - e_k + 1, & i=1,\\[2pt]
    u^{(k-2)}_i + c_k\,u^{(k-2)}_{i-1} + u^{(k-2)}_{i-2} - e_k\,u^{(k-4)}_{i-2},
      & 2\le i\le \lceil k/2\rceil-1,
  \end{cases}
\end{equation}
with the second half filled by persymmetry
\begin{equation}
\label{eq:ts_u_persymmetry}
    u^{(k)}_i=u^{(k)}_{k-1-i},
    \qquad \lceil k/2\rceil\le i\le k-1 .
\end{equation}
Writing
\begin{equation}
\label{eq:ts_gd}
  g_m=t_0+\bracket{\rho_m,u^{(m)}}+t_{m+1},\qquad
  d_m=t_1+\bracket{\rho_m^{(1)},u^{(m)}}+t_{m+2},
\end{equation}
where $\rho_m^{(1)}$ is the symbol shifted by one, the step-two scalars are
\begin{equation}
\label{eq:ts_coeffs}
  c_k=\frac{d_{k-4}}{g_{k-4}}-\frac{d_{k-2}}{g_{k-2}},\qquad
  e_k=\frac{g_{k-2}}{g_{k-4}} .
\end{equation}
As with the single-step split recurrences, $g_m$ and $d_m$ are formed from inner products, so the standard two-step split Durbin recurrence reduces the absolute arithmetic work but retains $\Theta(N\log N)$ span.
After the final split state has been computed, the nonsymmetric Durbin vector is recovered from two consecutive split states by the ordinary split reconstruction
\begin{align}
\label{eq:split_durbin_recover_alpha}
    \alpha_{N-1}
    &=\frac{\sum_i u^{(N)}_i-\sum_i u^{(N-1)}_i}
            {\sum_i u^{(N-1)}_i+2},\\
\label{eq:split_durbin_recover_y0}
    y^{(N)}_0&=u^{(N)}_0-\alpha_{N-1},\\
\label{eq:split_durbin_recover_yj}
    y^{(N)}_j
    &=y^{(N)}_{j-1}+u^{(N)}_j-u^{(N-1)}_{j-1}
      -\alpha_{N-1}u^{(N-1)}_{j-1},
      \qquad 1\le j\le N-1 .
\end{align}

\begin{algorithm}
\caption{Two-step split Durbin recursion}
\label{alg:two_step_split_durbin}
\begin{algorithmic}[1]
\STATE set $p\gets N\bmod 2$
\STATE compute the first two states $u^{(p)}$ and $u^{(p+2)}$ on the parity chain by the single-step split Durbin recurrence~\eqref{eq:split_gamma}--\eqref{eq:split_u_interior}
\FOR{$k=p+4,p+6,\ldots,N$}
    \STATE compute $g_{k-4}$, $d_{k-4}$, $g_{k-2}$, and $d_{k-2}$ from the inner products in~\eqref{eq:ts_gd}
    \STATE compute $c_k$ and $e_k$ from~\eqref{eq:ts_coeffs}
    \STATE \textbf{in parallel for} $i=0,\ldots,\lceil k/2\rceil-1$
        \STATE \quad compute the stored (left) half $u^{(k)}_i$ for $i=0,\ldots,\lceil k/2\rceil-1$ from~\eqref{eq:ts_u}
    \STATE fill the remaining (right) half $u^{(k)}_i$ for $i=\lceil k/2\rceil,\ldots,k-1$ by persymmetry $u^{(k)}_i=u^{(k)}_{k-1-i}$~\eqref{eq:ts_u_persymmetry}
\ENDFOR
\STATE recover $y^{(N)}$ from~\eqref{eq:split_durbin_recover_alpha}--\eqref{eq:split_durbin_recover_yj}
\STATE \textbf{return} $y^{(N)}$
\end{algorithmic}
\end{algorithm}

\subsection{Linear-Span Two-Step Split Durbin}
\label{sec:ls_two_step_durbin}

The shifted-reduction construction applies to~\eqref{eq:ts_u} exactly as it did to the single-step split recurrence. Using the same reduction quantity $U_{k,q}=\sum_{i=0}^{k-1}t_{1+i+q}u^{(k)}_i$ from~\eqref{eq:U_split_def}, the quantities in~\eqref{eq:ts_gd} are read directly off the maintained reduction as
\begin{equation}
\label{eq:ts_gd_from_U}
    g_m=t_0+U_{m,0}+t_{m+1},
    \qquad
    d_m=t_1+U_{m,1}+t_{m+2},
\end{equation}
so~\eqref{eq:ts_coeffs} closes on even levels alone. Substituting~\eqref{eq:ts_u} into $U_{k,q}$ and reindexing as in \ref{app:two_step_durbin_derivation}, all $u$-boundary terms cancel and the shifted products satisfy the closed two-step recurrence
\begin{align}
\label{eq:ts_U}
  U_{k,q}
  &=U_{k-2,q}+c_k\,U_{k-2,q+1}+U_{k-2,q+2}-e_k\,U_{k-4,q+2} \nonumber\\
  &\quad
    +c_k\bigl(t_{1+q}+t_{k+q}\bigr)
    +(1-e_k)\bigl(t_{2+q}+t_{k-1+q}\bigr).
\end{align}
The dependencies of~\eqref{eq:ts_U} are a constant number of earlier levels at $O(1)$ shifts in $q$, so the triangular domain again admits the wavefront schedule $t(k,q)=k$ and the algorithm has span $\Theta(N)$.

If the computation stops here and recovers the nonsymmetric Yule-Walker vector from two consecutive symmetric states $u^{(N)}$ and $u^{(N-1)}$, the transformed algorithm loses the classical two-step work saving: a step-by-two chain visits only one parity, so recovery would force a second parity chain. The effective adaptation is instead to use the shifted reductions only for the scalar coefficients and to carry the nonsymmetric Durbin output $y^{(k)}$ directly on the target parity.

The recovery formulas used for this direct output come from the original single-step split and Durbin updates. Let $r_j$ denote the single-step split ratio in~\eqref{eq:split_gamma}, so the two-step coefficients in~\eqref{eq:ts_u} are the composite quantities
\[
    e_k=r_{k-1}r_{k-2},
    \qquad
    c_k=2-r_k-r_{k-1}.
\]
Solving these two scalar identities gives the skipped single-step ratios
\begin{equation}
\label{eq:ts_ratio_recover}
    r_{k-1}=\frac{e_k}{r_{k-2}},
    \qquad
    r_k=2-c_k-r_{k-1}.
\end{equation}
Let $\alpha_j$ be the ordinary Durbin reflection coefficient appended when forming $y^{(j)}$. Comparing the single-step split update for $u^{(j)}=y^{(j)}+Jy^{(j)}$ with two ordinary Durbin vector updates gives
\begin{equation}
\label{eq:ts_alpha_recover}
    r_j=(1-\alpha_j)(1+\alpha_{j-1}),
    \qquad
    \alpha_j=1-\frac{r_j}{1+\alpha_{j-1}} .
\end{equation}
These are scalar recurrences, so they do not affect the leading $N^2$ work.
Once $\alpha_{k-1}$ and $\alpha_k$ are known, the nonsymmetric output advances by two ordinary Durbin vector updates:
\begin{align}
\label{eq:ts_y_first}
    z_i &= y^{(k-2)}_i+\alpha_{k-1}y^{(k-2)}_{k-3-i},
    \qquad 0\le i\le k-3,
    &
    z_{k-2}&=\alpha_{k-1},\\
\label{eq:ts_y_second}
    y^{(k)}_i &= z_i+\alpha_k z_{k-2-i},
    \qquad 0\le i\le k-2,
    &
    y^{(k)}_{k-1}&=\alpha_k .
\end{align}
Thus only one shifted-reduction parity chain is required. The symmetric vector $u^{(k)}$ need not be formed for the Durbin solve; it is only the reduction family $U$ that is maintained.

\begin{algorithm}
\caption{Linear-span two-step split Durbin recursion}
\label{alg:ls_two_step_durbin}
\begin{algorithmic}[1]
\STATE set $p\gets N\bmod 2$
\STATE compute $u^{(p)}$, $u^{(p+2)}$, $r_p$, $\alpha_p$, $y^{(p)}$, and $y^{(p+2)}$ by the original Durbin and split Durbin recurrences~\eqref{eq:gamma_def}--\eqref{eq:y_rec} and~\eqref{eq:split_gamma}--\eqref{eq:split_u_interior}
\STATE set $U_{p,q}\gets\sum_i t_{1+i+q}u^{(p)}_i$ and $U_{p+2,q}\gets\sum_i t_{1+i+q}u^{(p+2)}_i$ for $q=0,\ldots,N-p-2$
\FOR{$k=p+4,p+6,\ldots,N$}
    \STATE compute $g_{k-4}$, $d_{k-4}$, $g_{k-2}$, and $d_{k-2}$ from~\eqref{eq:ts_gd_from_U}
    \STATE compute $c_k$ and $e_k$ from~\eqref{eq:ts_coeffs}
    \STATE \textbf{in parallel for} $q=0,\ldots,N-k$
        \STATE \quad compute $U_{k,q}$ from~\eqref{eq:ts_U}
    \STATE recover $r_{k-1}$ and $r_k$ from~\eqref{eq:ts_ratio_recover}
    \STATE recover $\alpha_{k-1}$ and $\alpha_k$ from~\eqref{eq:ts_alpha_recover}
    \STATE \textbf{in parallel for} $i=0,\ldots,k-2$
        \STATE \quad compute the intermediate vector $z$ from~\eqref{eq:ts_y_first}
    \STATE \textbf{in parallel for} $i=0,\ldots,k-1$
        \STATE \quad compute $y^{(k)}$ from~\eqref{eq:ts_y_second}
\ENDFOR
\STATE \textbf{return} $y^{(N)}$
\end{algorithmic}
\end{algorithm}

The resulting two-step split Durbin linear-span algorithm was implemented and verified against the reference Yule-Walker solver (worst error $3.2\times10^{-14}$). The leading operation counts are $M=N^2$ and $A=\tfrac52N^2$. This is lower total work than the single-step split Durbin linear-span algorithm ($M=\tfrac34N^2$, $A=3N^2$), trading one quarter more multiplication for one half fewer additions, and it preserves $\Theta(N)$ span.

\section{The Levinson Family}
\label{sec:levinson_family}
We now treat the general Levinson problem. As in the Durbin family, each prior recurrence is presented before its linear-span modification. The Levinson family of algorithms contains the Schur-Levinson hybrid (Section~\ref{sec:hybrid}), the prior linear-span baseline.

\subsection{Levinson's Algorithm}
\label{sec:lev}

Levinson's algorithm~\cite{Levinson1947} solves a more general version of the Durbin problem. Instead of the special right-hand side $-\rho_N$, it allows an arbitrary vector $b_N=(b_0,\ldots,b_{N-1})^T\in\mathbb{R}^N$. The goal is to find $x_N\in\mathbb{R}^N$ such that
\[
    T_Nx_N=b_N .
\]
We describe two classic solutions to this problem.

\subsubsection{A Direct Solution}
The standard solution to Levinson's problem defines the following system of equations to discover $x_k$.

\begin{align}
    \label{eq:mu_def}
    \mu_k &= \frac{b_k - \bracket{J\rho_k,x_k}}{t_0 + \beta_k}\\
    \label{eq:x_def_dir}
    x_{k,i} &= \begin{cases}
        & k=0, \\
        x_{k-1,i} + \mu_k y_{k-1,k-1-i}, & i<k-1, \\
        \mu_{k-1}, & i=k-1.
    \end{cases}
\end{align}

The direct solution to the Levinson problem reuses the definitions of $\beta, \gamma$ and $y$ from Durbin's algorithm. Combining equations~\eqref{eq:beta_def},~\eqref{eq:gamma_def} and~\eqref{eq:y_rec} with~\eqref{eq:mu_def} and~\eqref{eq:x_def_dir} produces an algorithm with characteristics summarized in Table~\ref{tbl:work-span-dir-lev}.

\begin{algorithm}
\caption{Direct Levinson recursion}
\label{alg:direct_levinson}
\begin{algorithmic}[1]
\STATE set $x_{1,0}\gets b_0/t_0$, $y_{1,0}\gets -t_1/t_0$, and $\beta_1\gets\bracket{\rho_1,y_1}=-t_1^2/t_0$
\FOR{$k=1,\ldots,N-1$}
    \STATE compute $\mu_k$ from~\eqref{eq:mu_def}
    \FOR{$i=0,\ldots,k-1$}
        \STATE update $x_{k+1,i}$ from~\eqref{eq:x_def_dir}
    \ENDFOR
    \STATE update the Durbin auxiliary state $y_{k+1}$ and $\beta_{k+1}$
\ENDFOR
\end{algorithmic}
\end{algorithm}

\subsubsection{An Indirect Solution}
To combine the Levinson algorithm with Schur's algorithm, consider the following alternative construction of the Levinson solution. We characterize this method as \textit{indirect} because it requires $N^2/2$ more multiplications than the direct Levinson algorithm. Define $v_k$ such that $T_kv_k = e_0$ and $z_k$ such that $T_kz_k = b_k$. The following recurrence holds for $v_k$.

\begin{align}
    \label{eq:phi_def}
    \varphi_k &= \bracket{\rho_k,v_k} \\
    \label{eq:v_def}
    v_{k,i} &= \frac{1}{1-\varphi_{k-1}^2}\begin{cases}
        -\varphi_{k-1} v_{k-1,k-2}, & i=0, \\
        v_{k-1,i-1} -\varphi_{k-1} v_{k-1,k-2-i}, & 0<i<k-1, \\
        v_{k-1,i-1}, & i=k-1.
    \end{cases}
\end{align}
After finding the vector $v_k$, a \textit{bordering method}~\cite{Heinig-Rost} may be used to solve for $x_k$ in~\eqref{eq:eta_def} and~\eqref{eq:x_def_ind}.

\begin{align}
    \label{eq:eta_def}
    \eta_k &= b_{k+1} - \bracket{J\rho_k,x_k} \\
    \label{eq:x_def_ind}
    x_{k} &= \begin{cases}
        x_{k-1} + \eta_{k-1}v_k, & i<k-1, \\
        \eta_{k-1}v_k, & i=k-1.
    \end{cases}
\end{align}

Notice, unlike the direct solution, the indirect solution to the Levinson problem defines a new variable $v$ rather than reusing the definition of $y$ from Durbin's algorithm. Combining equations~\eqref{eq:phi_def},~\eqref{eq:v_def},~\eqref{eq:eta_def}, and~\eqref{eq:x_def_ind} produces an algorithm with characteristics summarized in Table~\ref{tbl:work-span-ind-lev}.


\begin{table}[h!]
\centering
\begin{minipage}[t]{0.47\textwidth}
    \centering
    \footnotesize
    \begin{tabular}{r | l l l}
         & M & A & Span \\
         \hline
         $\gamma$ & $N^2/2$ & $N^2/2$ & $\Theta(N \log N)$ \\
         y & $N^2/2$ & $N^2/2$ & $\Theta(N)$ \\
         $\mu$ & $N^2/2$ & $N^2/2$ & $\Theta(N \log N)$\\
         x & $N^2/2$ & $N^2/2$ & $\Theta(N)$ \\
         \hline
         Total & $2N^2$ & $2N^2$ & $\Theta(N\log N)$ \\
    \end{tabular}
    \caption{Work and span of Direct Levinson’s algorithm.}
    \label{tbl:work-span-dir-lev}
\end{minipage}\hfill
\begin{minipage}[t]{0.47\textwidth}
    \centering
    \footnotesize
    \begin{tabular}{r | l l l}
         & M & A & Span \\
         \hline
         $\varphi$ & $N^2/2$ & $N^2/2$ & $\Theta(N \log N)$ \\
         v & $N^2$ & $N^2/2$ & $\Theta(N)$ \\
         $\beta$ & $N^2/2$ & $N^2/2$ & $\Theta(N \log N)$\\
         x & $N^2/2$ & $N^2/2$ & $\Theta(N)$ \\
         \hline
         Total & $5N^2/2$ & $2N^2$ & $\Theta(N\log N)$ \\
    \end{tabular}
    \caption{Work and span of Indirect Levinson’s algorithm.}
    \label{tbl:work-span-ind-lev}
\end{minipage}
\end{table}

\subsection{Schur-Levinson Hybrid Algorithm}
\label{sec:hybrid}

Schur’s algorithm~\cite{Schur17} efficiently factors a Toeplitz matrix through an $LU$ decomposition using recurrence relations. The Schur-Levinson Hybrid algorithm ~\cite{Heinig-Rost} leverages these recurrence relations to avoid the inner product computations typically required by the Levinson algorithm, achieving a span of $\Theta(N)$. Importantly, this adaptation is made to the indirect Levinson algorithm to allow compatibility with the recurrence relations from Schur's algorithm.

The shifted Toeplitz vectors $\rho_k^{(q)}$ defined in Section~\ref{sec:preliminaries} are used to keep all reductions in recurrence form.

The first inner product used in the indirect Levinson algorithm is required to compute $\varphi_k$~\eqref{eq:phi_def}. Defining $V^+_k$ and $V^-_k$ in the following way produces the identity $\varphi_k = V^+_{k,0}$.

\begin{align}
    V^+_{k,q} &= \bracket{\rho^{(q)}_k,v_k} \\ 
    V^-_{k,q} &= \bracket{J\rho^{(q)}_k,v_k} 
\end{align}

Conveniently, $V^+_k$ and $V^-_k$ obey the following recurrence which may be used to compute them without the use of inner products. Define an intermediate value $\delta_k=1/(1-\gamma_k^2)$. The values of $V^\pm_{k+1}$ may be computed using $\delta_k$, $\gamma_k$, and $V^\pm_k$ in the following way.

\begin{align}
\label{eq:Vp_rec}
    V^+_{k,q} &= \delta_k(V^+_{k-1,q+1} - \gamma_{k-1}V^-_{k-1,q})\;\;\; \forall q\in[0..N-k+1]\\
\label{eq:Vm_rec}
    V^-_{k,q} &= \delta_k(V^-_{k-1,q} - \gamma_{k-1}V^+_{k-1,q+1})\;\;\; \forall q\in[0..N-k+1]
\end{align} 

The dependences between values of $V^\pm_{k}$ and $V^\pm_{k-1}$ imply the final value $V^+_{N,0}$ depends transitively on the values of $V^\pm_{1,q}$ for all $q\in[0..N-1]$. These initial values may be computed in linear span  directly via dot product because each product is between two vectors of length one.

The value $\eta_k$ is also computed through inner products in the indirect Levinson algorithm, so it must be computed indirectly to attain a linear-span algorithm. Defining a variable $X^-_{k,q} = \bracket{J\rho^{(q)}_k, x_k}$ produces the identity $\eta_k = b_{k+1} - X^-_{k,0}$. Once again, $X^-_k$ may be computed through a recurrence rather than by inner product.

\begin{align}
\label{eq:X_rec}
    X^-_{k,q} = X^-_{k-1,q} + \eta_kV^-_{k,q} ~~ \forall q\in[0..N-k+1]
\end{align}

Inspecting the dependence between $X^-_{k}$ and $X^-_{k-1}$ shows that the final value $X^-_{N,0}$ depends transitively on $X^-_{1,q}$ for all $q\in[0..N-1]$. These initial values may be computed in linear span directly via dot product.

The complexity of the Schur-Levinson Hybrid algorithm is summarized by Table~\ref{tbl:work-span-hybrid}. This efficient computation of $X^-$ may be used to compute $\eta$~\eqref{eq:eta_def} in linear-span by avoiding direct evaluation of the $\bracket{J\rho_k,x_k}$ term.

\begin{table}
    \centering
    \begin{tabular}{r | l l l}
         & M & A & Span \\
         \hline
         $V^\pm$ & $2N^2$ & $N^2$ & $\Theta(N)$ \\
         v & $N^2/2$ & $N^2/2$ & $\Theta(N)$ \\
         $X^-$ & $N^2/2$ & $N^2/2$ & $\Theta(N)$\\
         x & $N^2/2$ & $N^2/2$ & $\Theta(N)$ \\
         \hline
                 Total & $7N^2/2$ & $5N^2/2$ & $\Theta(N)$ \\
    \end{tabular}
    \caption{Work and Span of Schur-Levinson Hybrid Solution    \label{tbl:work-span-hybrid}}
\end{table}

\subsection{Linear-Span Levinson Algorithm}
\label{sec:ls_levinson}

For the Levinson problem, we once again specialize to the approach of the Schur-Levinson Hybrid method for the relevant context. We begin by reusing the definition of the variable $X^-$~\eqref{eq:X_def_ls_lev}.  

\begin{align}
\label{eq:X_def_ls_lev}
    X^-_{k,q} = \bracket{J\rho^{(q)}_k,x_k}
\end{align}

In the Schur-Levinson Hybrid, a recurrence relation for $X^-$ was used to avoid direct computation of the inner product. However, this recurrence relation~\eqref{eq:X_rec} relies on the values of $V^-$ and transitively $V^+$. Rather than computing $V^\pm$, we instead develop a recurrence relation for $X^-$ which uses $Y^+$ from~\eqref{eq:Yplus_rec}. This formula is given by~\eqref{eq:X_rec_ls_lev} and its derivation is found in \ref{app:X_lev_derivation}.

\begin{align}
\label{eq:X_rec_ls_lev}
    X^-_{k,q} = X^-_{k-1,q+1} + \mu_{k-1}(Y^+_{k-1,q+1} + t_{q}) ~~ \forall q \in [0..k]
\end{align}

Eq.~\eqref{eq:mu_redef} shows how the values of $X^-$ and $Y^+$ may be used to compute $\mu$ in linear-span by replacing the terms $\bracket{J\rho_k,x_k}$ and $\beta_k$ with $X^-_{k,0}$ and $Y^+_{k,0}$ respectively.
Inspecting the dependence between $X^-_{k}$ and $X^-_{k-1}$ shows that the final values $X^-_{N,0}$ depend transitively on $X^-_{1,q}$ for all $q\in[0..N-1]$. These initial values may be computed in linear span directly via dot product.

\begin{align}
\label{eq:mu_redef}
    \mu_{k} &= \frac{b_k + X^-_{k,0}}{t_0 + Y^+_{k,0}}
\end{align}

\begin{algorithm}
\caption{Linear-span Levinson recursion}
\label{alg:ls_levinson}
\begin{algorithmic}[1]
\STATE set $y_{1,0}\gets -t_1/t_0$ and $x_{1,0}\gets b_0/t_0$
\STATE set $Y^+_{1,q}\gets t_{1+q}y_{1,0}$, $Y^-_{1,q}\gets t_{1+q}y_{1,0}$, and $X^-_{1,q}\gets t_{1+q}x_{1,0}$ for $q=0,\ldots,N-1$
\FOR{$k=1,\ldots,N-1$}
    \STATE compute $\gamma_k$ from~\eqref{eq:gamma_def_ls} and $\mu_k$ from~\eqref{eq:mu_redef}
    \STATE \textbf{in parallel for} $q=0,\ldots,N-k-1$
        \STATE \quad compute $Y^+_{k+1,q}$ and $Y^-_{k+1,q}$ from~\eqref{eq:Yplus_rec}--\eqref{eq:Yminus_rec}
        \STATE \quad compute $X^-_{k+1,q}$ from~\eqref{eq:X_rec_ls_lev}
    \STATE \textbf{in parallel for} $i=0,\ldots,k-1$
        \STATE \quad update $y_{k+1,i}$ from~\eqref{eq:y_rec}
        \STATE \quad update $x_{k+1,i}$ from~\eqref{eq:x_def_dir}
\ENDFOR
\STATE \textbf{return} $x_N$
\end{algorithmic}
\end{algorithm}

\subsubsection{Implementation}

The linear-span solution to the Levinson problem described above requires evaluation of eqns.~\eqref{eq:X_rec_ls_lev} and~\eqref{eq:mu_redef} over a triangular domain of size $N^2/2$. The dependencies in this domain admit the wavefront schedule $t(k,q)=k$~\cite{karp-miller-winograd, lamport-74}. The wavefront schedule has span $\Theta(N)$ producing an algorithm with total span $\Theta(N)$ as summarized in Table~\ref{tab:ls_lev}. 

\begin{table}
    \centering
    \begin{tabular}{r | l l l}
         & M & A & Span \\
         \hline
         $Y$ & $N^2$ & $N^2$ & $\Theta(N)$ \\
         y & $N^2$ & $N^2/2$ & $\Theta(N)$ \\
         $X$ & $N^2/2$ & $N^2$  & $\Theta(N)$ \\
         $x$ & $N^2/2$ & $N^2/2$ &  $\Theta(N)$ \\
         \hline
         Total & $5N^2/2$ & $4N^2$ & $\Theta(N)$ \\
    \end{tabular}
    \caption{Work and Span of Linear-Span Levinson Algorithm  \label{tab:ls_lev}}
\end{table}





\subsection{Split Levinson}

For an arbitrary right-hand side, the split Levinson algorithm~\cite{splitlevinson,Melman2001} defines
\begin{equation}
    s^{(k)} = b^{(k)} + Jb^{(k)}, \qquad T_k\omega^{(k)} = s^{(k)}.
\end{equation}
Using the split Durbin vector $u^{(k)}$, the standard split Levinson scalar update has the form
\begin{equation}
    \label{eq:split_phi}
    \varphi_k =
    \frac{\bracket{\rho_{k-1},\omega^{(k-1)}} -
          \bracket{\rho_{k-2},\omega^{(k-2)}} - b_k + b_{k-1}}
         {t_0 + \bracket{\rho_{k-2},u^{(k-2)}} + t_{k-1}},
\end{equation}
with symmetric-vector update
\begin{align}
    \label{eq:split_w_boundary}
    \omega^{(k)}_0 = \omega^{(k)}_{k-1}
        &= \omega^{(k-1)}_0-\varphi_k
         = \omega^{(k-1)}_{k-2}-\varphi_k, \\
    \label{eq:split_w_interior}
    \omega^{(k)}_j
        &= \omega^{(k-1)}_j+\omega^{(k-1)}_{j-1}
           -\omega^{(k-2)}_{j-1}
           -\varphi_k u^{(k-2)}_{j-1},
           \qquad 1\leq j\leq k-2 .
\end{align}
The final solution is recovered from $\omega^{(N)}$ and $u^{(N-1)}$ using the usual split reconstruction. Like split Durbin, the prior split Levinson recurrence reduces arithmetic work but retains the $\Theta(N\log N)$ span caused by inner-product reductions. The full split Levinson solve also includes the split Durbin computation.

\subsection{Linear-Span Split Levinson}

The denominator in~\eqref{eq:split_phi} is supplied by the linear-span split Durbin quantities $U$. For the split Levinson numerator, define
\begin{equation}
    \label{eq:W_split_def}
    W_{k,q} = \sum_{i=0}^{k-1} t_{1+i+q}\omega^{(k)}_i.
\end{equation}
Using the split Levinson update~\eqref{eq:split_w_boundary}--\eqref{eq:split_w_interior}, these shifted products obey the recurrence derived in \ref{app:split_levinson_derivation}:
\begin{equation}
    \label{eq:W_split_rec}
    W_{k,q}
    =
    W_{k-1,q} + W_{k-1,q+1} - W_{k-2,q+1}
    - \varphi_k\left(U_{k-2,q+1}+t_{1+q}+t_{k+q}\right).
\end{equation}
Thus~\eqref{eq:split_phi} can be evaluated using $W_{k-1,0}$, $W_{k-2,0}$, and $U_{k-2,0}$, avoiding direct inner products.

The dependencies of~\eqref{eq:U_split_rec} and~\eqref{eq:W_split_rec} are confined to preceding $k$-levels and shifted $q$-indices, so the triangular iteration domains admit the same wavefront schedule $t(k,q)=k$ used in the non-split algorithms. Consequently, both split extensions have span $\Theta(N)$. The full linear-span split Levinson solve (computing $U,u,W,\omega$) is measured at $M=\tfrac32 N^2$ and $A=\tfrac{25}{4}N^2$; this and the leading work of every other algorithm is collected in Table~\ref{tab:master_complexity} (Section~\ref{sec:complexity_summary}).

These formulas were checked against a reference implementation by comparing the split and split-linear-span outputs against the standard Durbin and Levinson solvers for several Toeplitz matrix families, with worst residual $1.5\times10^{-14}$. As described in Section~\ref{sec:op_counting}, the implementation maintains the shifted reductions $U$ and $W$ by their recurrences~\eqref{eq:U_split_rec} and~\eqref{eq:W_split_rec} rather than recomputing the inner products, so the measured operation counts realize the op-optimal leading coefficients quoted above.

\subsection{Two-Step Split Levinson}
\label{sec:two_step_levinson}

The prefix split recurrence~\eqref{eq:split_w_boundary}--\eqref{eq:split_w_interior} can be collapsed by two levels, but doing so is not the effective two-step Levinson transformation. The prefix quantity $\omega^{(k)}=x^{(k)}+Jx^{(k)}$ still needs consecutive-level information to recover $x^{(N)}$, so a literal step-by-two prefix transform inherits the same opposite-parity penalty that the direct-output Durbin variant avoids.

The effective Levinson adaptation uses Melman's even--odd split Levinson state~\cite{Melman2001,two-step-even-odd}. For $M\in\{N,N-2\}$, define
\begin{equation}
    s^{(M)}=b^{(M)}+Jb^{(M)}.
\end{equation}
For each $k$ with the same parity as $M$, let $s_M^{[k]}$ be the centered length-$k$ window of $s^{(M)}$, and define
\begin{equation}
\label{eq:centered_h_def}
    T_k h_M^{(k)}=s_M^{[k]} .
\end{equation}
Thus $h_N^{(N)}=\omega^{(N)}$ and $h_{N-2}^{(N-2)}=\omega^{(N-2)}$. If the centered window grows from length $k$ to $k+2$, the new boundary value is the left endpoint of $s_M^{[k+2]}$. Writing this value as $\ell_{M,k}$, the even--odd update is
\begin{equation}
\label{eq:centered_h_update}
    h_M^{(k+2)}
    =
    \bigl(\lambda_{M,k},\; h_M^{(k)}+\lambda_{M,k}u^{(k)},\; \lambda_{M,k}\bigr),
\end{equation}
where
\begin{equation}
\label{eq:centered_lambda}
    \lambda_{M,k}
    =
    \frac{\ell_{M,k}-H_{M,k,0}}
         {t_0+U_{k,0}+t_{k+1}} .
\end{equation}
The denominator is supplied by the same-parity two-step Durbin quantity maintained for $u^{(k)}$ and $U_{k,q}$. The only new reduction family is
\begin{equation}
\label{eq:centered_H_def}
    H_{M,k,q}=\sum_{i=0}^{k-1} t_{1+i+q}h_{M,i}^{(k)} .
\end{equation}
Substituting~\eqref{eq:centered_h_update} into~\eqref{eq:centered_H_def}, as shown in \ref{app:two_step_levinson_derivation}, gives the shifted recurrence
\begin{equation}
\label{eq:centered_H_rec}
    H_{M,k+2,q}
    =
    H_{M,k,q+1}
    +\lambda_{M,k}\bigl(U_{k,q+1}+t_{1+q}+t_{k+2+q}\bigr).
\end{equation}
The live $q$-domain has width $(M-k)/2$, rather than $M-k$, because the right-hand side is centered while $k$ grows by two. This is the essential savings over the prefix $\omega$ recurrence.

The centered-chain initialization is the base case of~\eqref{eq:centered_h_def}: if $p=0$, $h_M^{(0)}$ is the empty vector and $H_{M,0,q}=0$; if $p=1$, $h_M^{(1)}$ is the one-entry solution of $T_1h_M^{(1)}=s_M^{[1]}$, so $h_{M,0}^{(1)}=s_{M,0}^{[1]}/t_0$ and $H_{M,1,q}=t_{1+q}h_{M,0}^{(1)}$.

After computing $h_N^{(N)}=\omega^{(N)}$ and $h_{N-2}^{(N-2)}=\omega^{(N-2)}$, the missing consecutive state $\omega^{(N-1)}$ is recovered in $O(N)$ work. This recovery also requires $u^{(N-1)}$. The same-parity states $u^{(N-2)}$ and $u^{(N-4)}$ do not determine $u^{(N-3)}$ in general, so the implementation maintains the opposite two-step Durbin parity chain through level $N-1$ to supply $u^{(N-1)}$. Then compute the scalar
\begin{equation}
\label{eq:centered_eta}
    \eta =
    \frac{-\bracket{u^{(N-1)},b^{(N-1)}}-\bracket{\rho_{N-2},\omega^{(N-2)}}-b_N+b_{N-1}}
         {t_0+U_{N-2,0}+t_{N-1}},
\end{equation}
where the identity $\bracket{\rho_{N-1},\omega^{(N-1)}}=-\bracket{u^{(N-1)},b^{(N-1)}}$ removes the apparent dependence on the unknown $\omega^{(N-1)}$. The missing even vector is then obtained sequentially by
\begin{align}
\label{eq:centered_w_nm1_0}
    \omega^{(N-1)}_0 &= \omega^{(N)}_0+\eta,\\
\label{eq:centered_w_nm1_j}
    \omega^{(N-1)}_j
    &= \omega^{(N)}_j-\omega^{(N-1)}_{j-1}
       +\omega^{(N-2)}_{j-1}
       +\eta\,u^{(N-2)}_{j-1},
       \qquad 1\le j\le N-2 .
\end{align}
Finally, the ordinary split reconstruction gives
\begin{align}
\label{eq:centered_mu}
    \mu_{N-1}
    &=\frac{\sum_i\omega^{(N)}_i-\sum_i\omega^{(N-1)}_i}
            {\sum_i u^{(N-1)}_i+2},\\
\label{eq:centered_x_0}
    x^{(N)}_0&=\omega^{(N)}_0-\mu_{N-1},\\
\label{eq:centered_x_j}
    x^{(N)}_j
    &=x^{(N)}_{j-1}+\omega^{(N)}_j-\omega^{(N-1)}_{j-1}
      -\mu_{N-1}u^{(N-1)}_{j-1},
      \qquad 1\le j\le N-1 .
\end{align}

\begin{algorithm}
\caption{Two-step even--odd split Levinson recursion}
\label{alg:two_step_levinson}
\begin{algorithmic}[1]
\STATE run the standard two-step split Durbin recursion~\cite{two-step-even-odd} to compute the required $u^{(k)}$ states
\FOR{$M\in\{N,N-2\}$}
    \STATE set $p\gets M\bmod 2$ and initialize $h_M^{(p)}$ from the base case of~\eqref{eq:centered_h_def}
    \FOR{$k=p,p+2,\ldots,M-2$}
        \STATE compute the direct inner product $H_{M,k,0}=\sum_i t_{1+i}h^{(k)}_{M,i}$
        \STATE compute $\lambda_{M,k}$ from~\eqref{eq:centered_lambda}
        \STATE \textbf{in parallel for} $i=0,\ldots,k+1$
            \STATE \quad compute $h_M^{(k+2)}$ from~\eqref{eq:centered_h_update}
    \ENDFOR
\ENDFOR
\STATE recover $\omega^{(N-1)}$ and $x^{(N)}$ from~\eqref{eq:centered_eta}--\eqref{eq:centered_x_j}
\STATE \textbf{return} $x^{(N)}$
\end{algorithmic}
\end{algorithm}

\begin{algorithm}
\caption{Linear-span two-step even--odd split Levinson recursion}
\label{alg:ls_two_step_levinson}
\begin{algorithmic}[1]
\STATE run the two-step split Durbin core on the parity chain ending at $N-2$ to compute the $u^{(k)}$ and $U_{k,q}$ states needed by the centered $H$ chains
\STATE run the opposite two-step split Durbin parity chain through level $N-1$ to obtain $u^{(N-1)}$ for reconstruction
\FOR{$M\in\{N,N-2\}$}
    \STATE set $p\gets M\bmod 2$ and initialize $h_M^{(p)}$ and $H_{M,p,q}$ from the base cases of~\eqref{eq:centered_h_def} and~\eqref{eq:centered_H_def}
    \FOR{$k=p,p+2,\ldots,M-2$}
        \STATE compute the boundary value $\ell_{M,k}$ of the next centered window
        \STATE compute $\lambda_{M,k}$ from~\eqref{eq:centered_lambda}
        \STATE \textbf{in parallel for} $q=0,\ldots,(M-k)/2-1$
            \STATE \quad compute $H_{M,k+2,q}$ from~\eqref{eq:centered_H_rec}
        \STATE \textbf{in parallel for} $i=0,\ldots,k+1$
            \STATE \quad compute $h_M^{(k+2)}$ from~\eqref{eq:centered_h_update}
    \ENDFOR
\ENDFOR
\STATE set $\omega^{(N)}=h_N^{(N)}$ and $\omega^{(N-2)}=h_{N-2}^{(N-2)}$
\STATE read $u^{(N-1)}$ from the opposite Durbin parity chain
\STATE compute $\eta$ from~\eqref{eq:centered_eta}
\STATE compute $\omega^{(N-1)}$ from~\eqref{eq:centered_w_nm1_0}--\eqref{eq:centered_w_nm1_j}
\STATE compute $\mu_{N-1}$ and $x^{(N)}$ from~\eqref{eq:centered_mu}--\eqref{eq:centered_x_j}
\STATE \textbf{return} $x^{(N)}$
\end{algorithmic}
\end{algorithm}

The centered $H$ chains need one symmetric two-step Durbin parity chain for the same-parity states $u^{(k)}$ and $U_{k,q}$, and the final split reconstruction needs the opposite Durbin parity chain to provide $u^{(N-1)}$. Together these two Durbin chains have leading cost $M=\tfrac32N^2$ and $A=\tfrac{19}{4}N^2$. Each centered right-hand-side chain costs $M=\tfrac14N^2$ and $A=\tfrac12N^2$, and two such chains are needed, for $M=N$ and $M=N-2$. The total leading work is therefore
\[
    M=\frac94N^2,\qquad A=6N^2,
\]
with span $\Theta(N)$. Unlike the two-step split Durbin variant, this is \emph{not} a work reduction over the single-step linear-span split Levinson algorithm ($M=\tfrac32N^2$, $A=\tfrac{25}{4}N^2$); the multiplication count is in fact about $1.5\times$ larger. The reason is structural and parallels the Durbin analysis of Section~\ref{sec:ls_two_step_durbin}. Recovering the nonsymmetric solution requires two \emph{consecutive} symmetric states of opposite parity, $u^{(N-1)}$ and $u^{(N-2)}$; in particular $u^{(N-1)}$ cannot be recovered from the same-parity chain, because forming $u^{(N)}$ from the length-$N$ row would require the out-of-range entry $t_N$. A step-by-two chain visits a single parity, so both parity chains must be run. Their combined reduction state visits every level just as the single-step method does, while each interior point now carries the two step-two coefficients $\psi_k,\chi_k$ in place of the single $\varphi_k$; two parity chains at two coefficients per point is the source of the roughly doubled multiplication count. The linear-span two-step even--odd split Levinson is therefore best read as a completeness result---the shifted-reduction construction extends to Melman's centered even--odd two-step state in $\Theta(N)$ span---rather than as a flop improvement: the classical two-step saving lives in the vector-update stage, which the transform makes subordinate to the reduction state.


\section{Complexity Summary}
\label{sec:complexity_summary}

\begin{figure}
    \centering
    \begin{tikzpicture}
    \begin{axis}[
        ybar stacked,
        bar width=28pt,
        width=\textwidth,
        height=0.44\textwidth,
        ymin=0,
        ymax=9,
        ylabel={Leading coefficient of $N^2$},
        symbolic x coords={SLH,LS-L,LS-SL,LS-TSEOSL},
        xtick=data,
        xticklabels={SLH,LS-L,LS-SL,LS-TSEOSL},
        x tick label style={font=\footnotesize},
        ymajorgrids=true,
        grid style={gray!20},
        legend style={at={(0.5,1.03)},anchor=south,legend columns=2,draw=none},
        enlarge x limits=0.20,
        every node near coord/.append style={
            /pgf/number format/fixed,
            /pgf/number format/precision=2
        },
    ]
    \addplot+[draw=black,fill=oiBlue,nodes near coords,nodes near coords style={font=\scriptsize\bfseries,text=white}] coordinates {
        (SLH,3.5)
        (LS-L,2.5)
        (LS-SL,1.5)
        (LS-TSEOSL,2.25)
    };
    \addplot+[draw=black,fill=oiOrange,nodes near coords,nodes near coords style={font=\scriptsize\bfseries,text=black}] coordinates {
        (SLH,2.5)
        (LS-L,4.0)
        (LS-SL,6.25)
        (LS-TSEOSL,6.0)
    };
    \legend{Multiplications,Additions/subtractions}
    \end{axis}
    \end{tikzpicture}
    \caption{Leading work coefficients for Levinson-family algorithms with $\Theta(N)$ span. SLH is the Schur-Levinson hybrid baseline for the base Levinson problem. LS-L is the proposed base Levinson algorithm and the equal-span reference for LS-SL. LS-TSEOSL is the proposed centered even--odd linear-span two-step split Levinson algorithm.}
    \label{fig:levinson_complexity_comparison}
\end{figure}
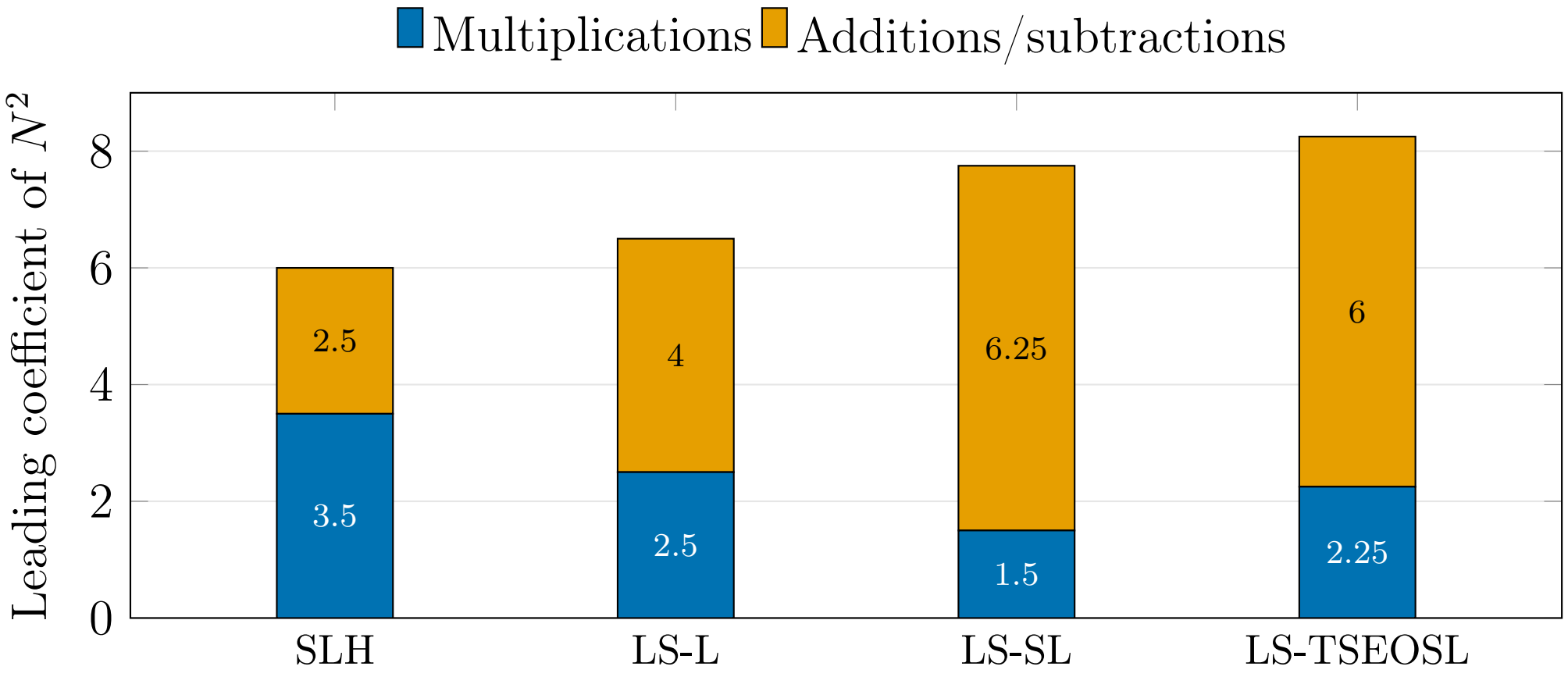

Table~\ref{tab:master_complexity} collects the leading $N^2$ work coefficients of every algorithm discussed in this paper, and Figures~\ref{fig:durbin_complexity_comparison} and~\ref{fig:levinson_complexity_comparison} display the linear-span algorithms by problem family. We use the following abbreviations: SLH for the Schur-Levinson hybrid, D for Durbin, L for Levinson, SD for split Durbin, SL for split Levinson, TSD for two-step split Durbin, TSEOSL for two-step even--odd split Levinson, and LS- as a prefix for the proposed linear-span version of a recurrence. The classical and previously published coefficients are taken from the cited literature. For the proposed linear-span variants, the coefficients can be obtained by summing the per-level arithmetic in the recurrences, but we report the values verified by the operation counter of Section~\ref{sec:op_counting}. The counter also reproduces the classical Durbin and Levinson costs and verifies that the linear-span implementations maintain their shifted reductions by recurrence rather than by inner product. The two-step rows are the most sensitive to the chosen state: the original two-step algorithms have the lowest work but retain $\Theta(N\log N)$ span, while the direct-output Durbin and centered even--odd Levinson variants in Sections~\ref{sec:ls_two_step_durbin} and~\ref{sec:two_step_levinson} preserve the two-step state choices in linear span.

\begin{table}
    \centering
    \resizebox{\textwidth}{!}{%
    \begin{tabular}{l l c c c}
    \hline
    Family & Algorithm & $M$ & $A$ & Span \\
    \hline
    prior LS & Schur-Levinson hybrid (SLH)~\cite{Heinig-Rost} & $7/2$ & $5/2$ & $\Theta(N)$ \\
    \hline
    \multirow{6}{*}{Durbin}
      & Durbin (D) & $1$ & $1$ & $\Theta(N\log N)$ \\
      & Linear-span Durbin (LS-D) & $3/2$ & $5/2$ & $\Theta(N)$ \\
      & Split Durbin (SD) & $1/2$ & $1$ & $\Theta(N\log N)$ \\
      & Linear-span split Durbin (LS-SD) & $3/4$ & $3$ & $\Theta(N)$ \\
      & Two-step split Durbin (TSD)~\cite{two-step-even-odd} & $1/2$ & $7/8$ & $\Theta(N\log N)$ \\
      & Linear-span two-step split Durbin (LS-TSD) & $1$ & $5/2$ & $\Theta(N)$ \\
    \hline
    \multirow{6}{*}{Levinson}
      & Levinson (L) & $2$ & $2$ & $\Theta(N\log N)$ \\
      & Linear-span Levinson (LS-L) & $5/2$ & $4$ & $\Theta(N)$ \\
      & Split Levinson (SL) & $1$ & $9/4$ & $\Theta(N\log N)$ \\
      & Linear-span split Levinson (LS-SL) & $3/2$ & $25/4$ & $\Theta(N)$ \\
      & \begin{tabular}[c]{@{}l@{}}Two-step even--odd\\split Levinson (TSEOSL)~\cite{two-step-even-odd}\end{tabular} & $1$ & $7/8$ & $\Theta(N\log N)$ \\
      & \begin{tabular}[c]{@{}l@{}}Linear-span two-step\\even--odd split Levinson (LS-TSEOSL)\end{tabular} & $9/4$ & $6$ & $\Theta(N)$ \\
    \hline
    \end{tabular}
    }
    \caption{Leading $N^2$ work coefficients for all algorithms. Classical and prior-method coefficients come from the cited literature; coefficients for the proposed linear-span variants were verified with the operation counter (Section~\ref{sec:op_counting}) run on correctness-verified implementations over $N=8,\ldots,48$. Rows prefixed by LS- are the linear-span shifted-reduction variants proposed here. Divisions are $O(N)$ for every algorithm and do not affect the $N^2$ term.}
    \label{tab:master_complexity}
\end{table}

Figures~\ref{fig:durbin_complexity_comparison} and~\ref{fig:levinson_complexity_comparison} summarize the leading $N^2$ work coefficients for the proposed linear-span transformations, separating the Durbin and Levinson problem families. The figures compare only algorithms with $\Theta(N)$ span. For the base Durbin and Levinson rows, the prior linear-span baseline is SLH, summarized in Table~\ref{tbl:work-span-hybrid}. For the split rows, the equal-span reference is the corresponding non-split linear-span algorithm, LS-D or LS-L, from Sections~\ref{sec:ls_durbin} and~\ref{sec:ls_levinson}; the classical split and two-step recurrences in Table~\ref{tab:master_complexity} reduce work but retain $\Theta(N\log N)$ span. The transformation gives its clearest work reduction on the base Durbin recurrence. The Levinson case reduces multiplications but increases additions. On the split recurrences, where symmetry has already removed much of the vector work, the same transformation has diminishing returns for the single-step prefix state. The two-step state choice matters, but in different ways for the two families. For Durbin, carrying $y^{(k)}$ directly on the target parity yields a genuine total-work trade against the single-step split form (one quarter more multiplication for one half fewer addition). For Levinson, the centered even--odd state is what makes the two-step transform \emph{viable} in linear span at all---the literal prefix $\omega^{(k)}$ chain is both more expensive and numerically poor---but it does not recover a net work saving: reconstructing the nonsymmetric solution still forces the opposite Durbin parity chain, so LS-TSEOSL costs more than LS-SL (Section~\ref{sec:two_step_levinson}).

\begin{figure}
    \centering
    \begin{tikzpicture}
    \begin{axis}[
        ybar stacked,
        bar width=28pt,
        width=\textwidth,
        height=0.44\textwidth,
        ymin=0,
        ymax=7,
        ylabel={Leading coefficient of $N^2$},
        symbolic x coords={SLH,LS-D,LS-SD,LS-TSD},
        xtick=data,
        xticklabels={SLH,LS-D,LS-SD,LS-TSD},
        x tick label style={font=\footnotesize},
        ymajorgrids=true,
        grid style={gray!20},
        legend style={at={(0.5,1.03)},anchor=south,legend columns=2,draw=none},
        enlarge x limits=0.20,
        every node near coord/.append style={
            /pgf/number format/fixed,
            /pgf/number format/precision=2
        },
    ]
    \addplot+[draw=black,fill=oiBlue,nodes near coords,nodes near coords style={font=\scriptsize\bfseries,text=white}] coordinates {
        (SLH,3.5)
        (LS-D,1.5)
        (LS-SD,0.75)
        (LS-TSD,1.0)
    };
    \addplot+[draw=black,fill=oiOrange,nodes near coords,nodes near coords style={font=\scriptsize\bfseries,text=black}] coordinates {
        (SLH,2.5)
        (LS-D,2.5)
        (LS-SD,3.0)
        (LS-TSD,2.5)
    };
    \legend{Multiplications,Additions/subtractions}
    \end{axis}
    \end{tikzpicture}
    \caption{Leading work coefficients for Durbin-family algorithms with $\Theta(N)$ span. SLH is the Schur-Levinson hybrid baseline for the base Durbin problem. LS-D is the proposed base Durbin algorithm and the equal-span reference for LS-SD. LS-TSD is the proposed linear-span two-step split Durbin algorithm.}
    \label{fig:durbin_complexity_comparison}
\end{figure}
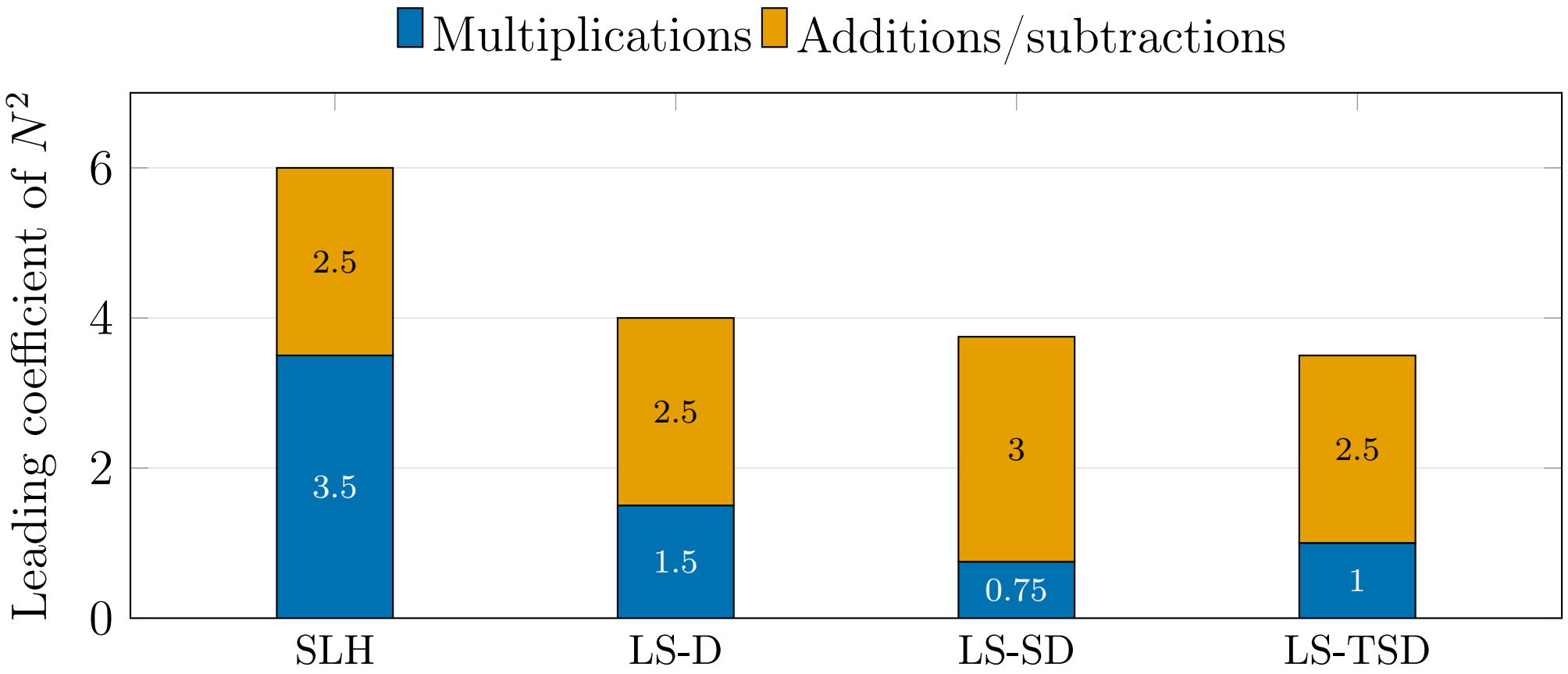

\section{Evaluation}
\label{sec:evaluation}

Stability analysis results are presented for the Durbin and Levinson problems using the method of evaluation established in~\cite{two-step-even-odd}. These experiments are not a theoretical stability proof; they provide computational evidence for how the new recurrences behave on representative matrix families. Results were collected using the IEEE 754 standard for 64-bit floating point encoding. For each sample, one hundred matrices of size $100\times 100$ were randomly generated using the KMS~\cite{KMS}, uniform random, and CVL~\cite{CVL} procedures. For a matrix $M$ and solution $x$ to the equation $Mx=b$, the error is computed as the Euclidean distance between the product $Mx$ and the true right-hand side $b$, normalized relative to the length of $b$. The presented results represent the mean of the base-ten logarithm of this relative residual; error bars indicate a single standard deviation, or a 67\% confidence interval. Implementations of the algorithms and of the stability harness are included with the accompanying artifact~\cite{ScarbroRajopadhye2026Artifact}.

\begin{figure}
    \centering
    \includegraphics[width=0.85\textwidth]{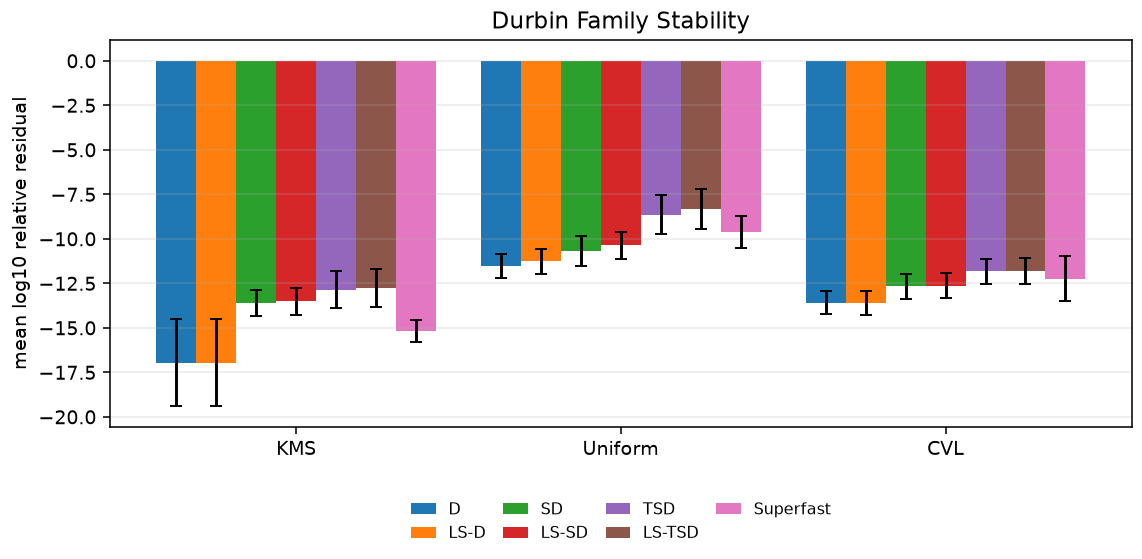}
    \caption{Stability analysis for the Durbin family: the base Durbin, split Durbin (SD), and two-step split Durbin (TSD) recurrences, each in its classical form and its proposed linear-span form (LS- prefix), together with a representative superfast $O(N\log^2 N)$ solver, on the KMS, uniform-random, and CVL matrix families. Classical Durbin (D) is the accuracy reference; each LS- bar pairs with the classical recurrence it specializes. More negative is more accurate. \label{fig:durbin_family_stab}}
\end{figure}

\begin{figure}
    \centering
    \includegraphics[width=0.85\textwidth]{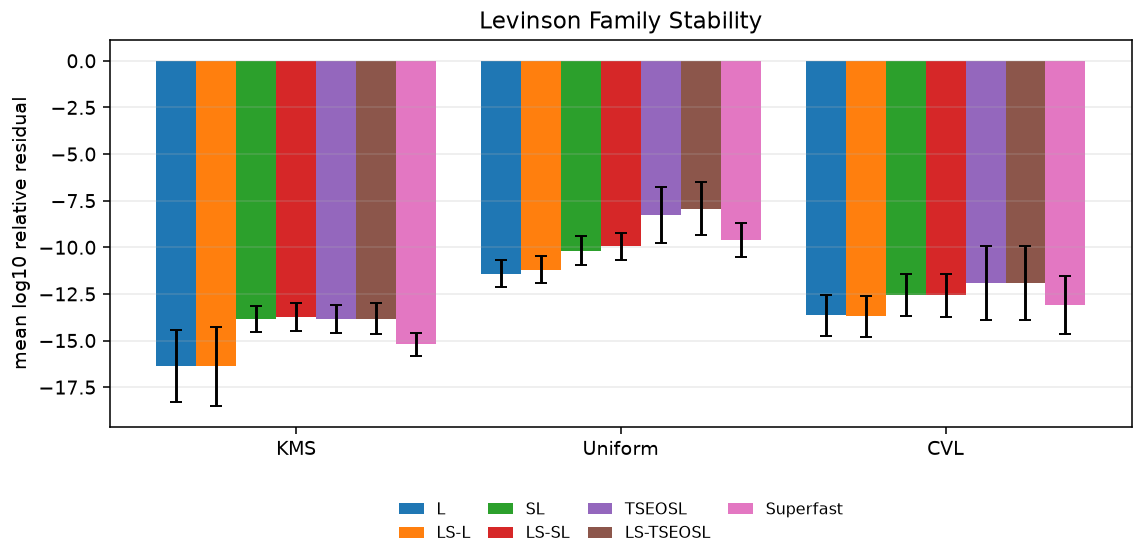}
    \caption{Stability analysis for the Levinson family: the base Levinson, split Levinson (SL), and two-step even--odd split Levinson (TSEOSL) recurrences, each in its classical form and its proposed linear-span form (LS- prefix), together with a representative superfast $O(N\log^2 N)$ solver, on the KMS, uniform-random, and CVL matrix families. Classical Levinson (L) is the accuracy reference; each LS- bar pairs with the classical recurrence it specializes. More negative is more accurate. \label{fig:levinson_family_stab}}
\end{figure}

We report results by problem family, against a single fixed set of comparators so that the families and algorithms can be read consistently. Figure~\ref{fig:durbin_family_stab} (Durbin family) and Figure~\ref{fig:levinson_family_stab} (Levinson family) each compare, on identical samples, three recurrences---the base recurrence, its single-step split form, and its two-step (double-split) form---each in both its classical $\Theta(N\log N)$-span formulation and our proposed $\Theta(N)$ linear-span formulation, so that the effect of the linear-span transform can be read directly against the very recurrence it specializes. The classical base algorithm doubles as the overall accuracy reference. As a point of contrast with the lower-work alternative discussed in the introduction, we also include a representative \superfast $O(N\log^2 N)$ solver. The \superfast comparator computes the reflection coefficients by the generalized Schur recurrence in doubled transfer-matrix form, forms the order-$N$ predictor by the analogous Levinson cascade, and applies $T_N^{-1}$ through the symmetric Gohberg--Semencul inverse formula~\cite{Trench1964,GohbergSemencul1972}; every polynomial product is evaluated with the FFT, and on well-conditioned positive-definite inputs the solver agrees with a dense reference solve to machine precision. We do not include the Schur-Levinson hybrid in these stability experiments. Our implementation of the hybrid is an unverified prototype, and including it would not yield a fair characterization of the hybrid's numerical behavior, which on positive-definite systems is already established in prior work~\cite{Brent_1999}. The KMS and CVL generators produce well-conditioned, effectively positive-definite Toeplitz matrices, whereas the uniform-random generator routinely produces indefinite, moderately ill-conditioned matrices (median condition number on the order of $10^{3}$); the three families therefore probe a range of regularity.

On the well-conditioned KMS and CVL families every solver is comparable, and the proposed base linear-span algorithms are essentially indistinguishable from the classical Durbin and Levinson algorithms (within roughly $0.2$ digits of mean log residual). The uniform-random family is more demanding, but not because it separates the base methods: at its observed conditioning the classical Durbin and Levinson algorithms and our base linear-span recurrences alike retain roughly ten to eleven digits (mean log relative residual near $-11.5$). We therefore make no claim that the linear-span transformation makes the base recurrences either more or less robust than the classical algorithms on indefinite inputs; it preserves the stability of the recurrence it specializes. We note that an early prototype hybrid implementation lost all accuracy on this family, but we traced that behavior to an unverified intermediate recurrence in the prototype rather than to a property of the hybrid algorithm, and so we draw no conclusion about the hybrid here.

The split and two-step recurrences trade accuracy for their reduced multiplication counts. Across all three families they remain stable, but trail the base recurrences by a few digits, with the gap widening on the harder uniform inputs: the single-step split forms give up roughly three digits relative to the base algorithms on the well-conditioned KMS family and one to two on the uniform family, and the two-step (double-split) forms are the least accurate of the recurrences, trailing the single-step split form by up to about a further digit on the ill-conditioned uniform inputs while staying within a fraction of a digit of it on KMS and CVL (consistent with their larger maintained and reconstruction state, Sections~\ref{sec:ls_two_step_durbin} and~\ref{sec:two_step_levinson}). The decisive comparison for this paper, though, is between each recurrence and its own linear-span transform: in every cell the proposed $\Theta(N)$-span form sits within a few tenths of a digit of the classical $\Theta(N\log N)$-span recurrence it specializes---within about a tenth of a digit on the well-conditioned KMS and CVL families and at most about a third of a digit on the indefinite uniform inputs (for instance split Durbin $-13.61$ against LS-SD $-13.52$ on KMS, and two-step even--odd split Levinson $-8.28$ against LS-TSEOSL $-7.94$ on the uniform family). The linear-span construction therefore inherits the numerical character of the split and two-step recurrences rather than altering it, just as the base linear-span recurrences inherit the stability of the classical Durbin and Levinson algorithms.

The \superfast solver gives a reference point from the lower-work end of the design space. It is bracketed by the base recurrences above and the two-step (double-split) forms below in every family, but its position relative to the single-step split forms depends on conditioning: on the well-conditioned KMS family it is the more accurate of the two, trailing only the base algorithms (about $-15.2$ against $-13.6$ for split Durbin), whereas on the indefinite uniform inputs it falls slightly below the single-step split forms (about $-9.6$ against $-10.7$) while still staying ahead of the two-step forms. Overall it trails the classical and base linear-span solvers by about one to two digits of mean log residual---roughly half a digit to a digit and a half on the well-conditioned KMS and CVL families and close to two digits on the indefinite uniform inputs. It is therefore not uniformly the least accurate solver, but neither does it match the digit-for-digit accuracy of the classical and base linear-span recurrences, consistent with the weaker stability guarantees that the \superfast class carries relative to Levinson~\cite{levinson_stability}.

\section{Related Work}
Toeplitz solving algorithms have been a fruitful area of optimization for eight decades. Approaches to this problem can be broken into three broad classes. 

First, there are \textit{superfast} algorithms which achieve complexities approaching $\mathcal{O}(N \log^2 N)$. These strategies~\cite{superfast,GALLIVAN1996343} use polynomial and FFT-based techniques, including the split-radix~\cite{Duhamel1984SplitRF} Fast Fourier Transform~\cite{Cooley1965}, but generally do not provide as strong a stability guarantee as Levinson methods~\cite{levinson_stability}. Classical inversion and representation formulas, including Trench and Gohberg-Semencul approaches~\cite{Trench1964,GohbergSemencul1972}, are also central to this line of Toeplitz algorithms.

A second class applies optimization directly to the Levinson algorithm to decrease the number of field operations by a constant factor while maintaining the $\Theta(N^2)$ work complexity and $\Theta(N\log N)$ span. The primary vein of this research uses the splitting method~\cite{splitlevinson}, which breaks the Levinson problem into even and odd subproblems using a polynomial abstraction of the Levinson algorithm recurrence relations. This method produces recurrence relations which progress by steps of two over the $k$ dimension. Numerous optimizations have been made to this strategy~\cite{Melman2001, two-step-even-odd, Heinig-Rost}. The symmetric strategy~\cite{symmetric} is distinct from the splitting method but produces the same type of optimization: reducing the work by a constant factor while leaving the span unchanged.

Finally, linear-span solutions to the Durbin and Levinson problems are provided by several hybridizations of related methods; specifically, the Schur and Bareiss algorithms for Toeplitz systems. The Schur-Levinson Hybridization~\cite{Heinig-Rost} presented in Section~\ref{sec:hybrid} is one such method. A large class of linear-span solvers is also derived from the Bareiss algorithm~\cite{Bareiss1969} to solve Toeplitz problems~\cite{BrentSystolic,EVANS01011997,DELOSME198675}. Our work resembles the structure of both the Schur and Bareiss based improvements, but reduces the number of operations by specializing these approaches to the Durbin, Levinson, and split Levinson-type recurrences.

\section{Future Work}
\label{sec:future}

Sections~\ref{sec:two_step_durbin} and~\ref{sec:two_step_levinson} show that the shifted-reduction construction reaches the broader families derived from the split Levinson optimization~\cite{splitlevinson,two-step-even-odd,Heinig-Rost,Melman2001}. They also show that the choice of state matters, though not uniformly across the two families: the literal prefix symmetric state is neither work-effective nor numerically well behaved; the direct-output Durbin state recovers a genuine work trade; and the centered even--odd Levinson state makes the two-step transform viable in linear span, but, because reconstruction still needs the opposite parity chain, does not by itself restore a work saving over the single-step split Levinson form. This suggests a structural criterion characterizing not only which recurrences the transform linearizes, but which state choices preserve the underlying work savings; making that criterion precise, and ideally mechanically checkable, is a natural direction.

\subsection{Polyhedral Analysis}
\label{sec:polyhedral_model}
One direction is to explore how (super) compilers can automatically discover this and related algorithms. The polyhedral model~\cite{amar-lam-pldi93, feautrier92a, pugh-omega-sc91, quinton-jvsp89, sanjay-fst-tcs, Wol87} is a mathematical formalism for reasoning about a class of computations and mapping them to accelerators, multi- and many-core architectures, distributed systems, and clouds using provably optimal transformations. The equations used in this paper are a natural fit for the model, and the steps to derive the linear-span algorithms can be described as transformations such as index set splitting~\cite{splitting,Narmour2025}, change of basis, and simplifying reductions~\cite{Gupta2006}.
However, current polyhedral analyses cannot derive this automatically. Specifically, the insight to introduce the $q$ index becomes apparent algebraically when attempting to match $Y^-$ and $Y^+$.  It is a challenge to develop such semantics-preserving algebraic transformations


\subsection{Hardware Contexts and Performance Evaluation}
The exact performance benefit provided by the proposed algorithms is dependent on the hardware context and is poorly estimated by counting asymptotic field operations; in this, and related, work. The true utility of the proposed algorithms is determined by a few characteristics of the hardware platform on which they are computed. One of these characteristics is the degree of parallelism provided, so that linear span may be effectively exploited. Another is the ratio in between the cost of floating point multiplication and addition, where cost is measured in both time and energy. The proposed algorithms are more likely to provide improvement when the relative cost between multiplication and addition is large and the degree of parallelism available scales with the size of the problem.

Since many of these algorithms are employed in signal-processing applications~\cite{starcore} in embedded systems with limited resources, direct hardware implementation, e.g., on FPGAs, is also an important problem. The evaluation in this paper reports arithmetic work, span, and numerical accuracy but not wall-clock parallel performance; a direct measurement of parallel speedup on a platform whose parallelism scales with the problem size---and where the achieved span, rather than the operation count, governs runtime---is left to future work, as it depends heavily on the target architecture and on an implementation tuned to it.

\subsection{Theoretical Stability}
\label{sec:future_stability}
The stability results in Section~\ref{sec:evaluation} are empirical: they establish that each shifted-reduction transform tracks the numerical behavior of the recurrence it specializes on the tested matrix families, but they do not constitute a backward-error analysis. A formal stability analysis of the shifted-reduction recurrences---quantifying how replacing an inner product by the maintained reduction family propagates rounding error, and characterizing the accuracy loss observed for the split and two-step states---is a natural and important direction that we leave to future work.

\section{Conclusion}

The Schur-Levinson hybrid algorithm provides a linear-span solution to both the Levinson and Durbin problems. However, the hybrid strategy is not a direct refinement of either the standard Durbin or Levinson algorithms; it largely reproduces Schur's structure and does not use the most direct Levinson strategy. This work presents direct shifted-reduction adaptations of the Durbin and Levinson recurrences that preserve linear span while reducing multiplication counts relative to the hybrid baseline. The same construction also applies to split Durbin and split Levinson recurrences, and to their two-step variants when the maintained state is chosen carefully: directly for Durbin, where it yields a work trade, and through Melman's centered even--odd state for Levinson, where it preserves $\Theta(N)$ span even though the opposite-parity reconstruction prevents a net flop reduction.

When these algorithms were first developed, parallelism in hardware was extremely limited. In that context, minimizing arithmetic operations was far more important than reducing span. As parallel architectures became dominant, the original formulations continued to be used without reconsideration of their sequential dependencies. Revisiting these classic methods from a modern parallel perspective reveals opportunities for improvement that were not apparent at the time of their discovery.

\appendix

\section{\texorpdfstring{Derivation of $Y^\pm$ Recurrence (eqns.~\eqref{eq:Yplus_rec},~\eqref{eq:Yminus_rec})}{Derivation of Y plus/minus Recurrence}}
\label{app:durb_derivation}
\begin{align}
    Y^+_{k,q} &= \bracket{\rho^{(q)}_k,y_k} \\
    &= \sum_{j=0}^{k-1} t_{1+q+j} y_{k,j} \\
    &= \sum_{j=0}^{k-2} t_{1+q+j} y_{k-1,j} + \gamma_{k-1} \left(\sum_{j=0}^{k-2} t_{1+q+j} y_{k-1,k-2-j}\right) + t_{q+k} \gamma_{k-1} \\
    &[j':=k-2-j] \nonumber \\
    &= \sum_{j=0}^{k-2} t_{1+q+j} y_{k-1,j} + \gamma_{k-1} \left(\sum_{j'=0}^{k-2} t_{1+q+(k-2-j')} y_{k-1,j'}\right) + t_{q+k} \gamma_{k-1} \\ 
    &= \sum_{j=0}^{k-2} t_{1+q+j} y_{k-1,j} + \gamma_{k-1} \left(\sum_{j'=0}^{k-2} t_{q+(k-1)-j'} y_{k-1,j'}\right) + t_{q+k} \gamma_{k-1} \\
    &= Y^+_{k-1,q} + \gamma_{k-1} (Y^-_{k-1,q} + t_{q+k})
\end{align}

\begin{align}
    Y^-_{k,q} &= \bracket{J\rho^{(q)}_k,y_k} \\
    &= \sum_{j=0}^{k-1} t_{q+k-j} y_{k,j} \\
    &= \sum_{j=0}^{k-2} t_{q+k-j} y_{k-1,j} + \gamma_{k-1} \left(\sum_{j=0}^{k-2} t_{q+k-j} y_{k-1,k-2-j}\right) + t_{1+q} \gamma_{k-1} \\
    &[j':=k-2-j] \nonumber \\
    &= \sum_{j=0}^{k-2} t_{q+k-j} y_{k-1,j} + \gamma_{k-1} \left(\sum_{j'=0}^{k-2} t_{q+k-(k-2-j')} y_{k-1,j'}\right) + t_{1+q} \gamma_{k-1} \\
    &= \sum_{j=0}^{k-2} t_{(q+1)+(k-1)-j} y_{k-1,j} + \gamma_{k-1} \left(\sum_{j'=0}^{k-2} t_{1+(q+1)+j'} y_{k-1,j'}\right) + t_{1+q} \gamma_{k-1} \label{eq:replace-y-minus}\\
    &= Y^-_{k-1,q+1} + \gamma_{k-1} \left(Y^+_{k-1,q+1} + t_{1+q}\right)
\end{align}

\section{\texorpdfstring{Derivation of $X^-$ Recurrence}{Derivation of X minus Recurrence}}
\label{app:X_lev_derivation}
\begin{align}
    X^-_{k,q} &= \sum_{j=0}^{k-1} t_{q+k-j} x_{k,j} \\
    &= \sum_{j=0}^{k-2} t_{q+k-j} x_{k-1,j} + \mu_{k-1}\left(\sum_{j=0}^{k-2} t_{q+k-j} y_{k-1,k-2-j}\right) + t_{1+q}\mu_{k-1} \\
    &[j':=k-2-j] \nonumber \\
    &= \sum_{j=0}^{k-2} t_{q+k-j} x_{k-1,j} + \mu_{k-1}\left(\sum_{j'=0}^{k-2} t_{q+k-(k-2-j')} y_{k-1,j'}\right) + t_{1+q}\mu_{k-1} \\
    &= \sum_{j=0}^{k-2} t_{(q+1)+(k-1)-j} x_{k-1,j} + \mu_{k-1}\left(\sum_{j'=0}^{k-2} t_{1+(q+1)+j'} y_{k-1,j'}\right) + t_{1+q}\mu_{k-1} \\
    &= X^-_{k-1,q+1} + \mu_{k-1}\left(Y^+_{k-1,q+1} + t_{1+q}\right)
\end{align}

\section{\texorpdfstring{Derivation of the Split Durbin $U$ Recurrence}{Derivation of the Split Durbin U Recurrence}}
\label{app:split_durbin_derivation}

The split Durbin recurrence updates the symmetric vector $u^{(k)}$ by
\begin{align}
    u^{(k)}_0 = u^{(k)}_{k-1}
    &= u^{(k-1)}_0-\gamma_k+1
     = u^{(k-1)}_{k-2}-\gamma_k+1, \\
    u^{(k)}_j
    &= u^{(k-1)}_j+u^{(k-1)}_{j-1}-\gamma_k u^{(k-2)}_{j-1},
    \qquad 1\le j\le k-2.
\end{align}
For the shifted products
\[
    U_{k,q}=\sum_{i=0}^{k-1}t_{1+i+q}u^{(k)}_i,
\]
substitution of the split update gives
\begin{align}
    U_{k,q}
    &= t_{1+q}(u^{(k-1)}_0-\gamma_k+1)
       + \sum_{j=1}^{k-2}t_{1+j+q}u^{(k-1)}_j \nonumber\\
    &\quad
       + \sum_{j=1}^{k-2}t_{1+j+q}u^{(k-1)}_{j-1}
       - \gamma_k\sum_{j=1}^{k-2}t_{1+j+q}u^{(k-2)}_{j-1}
       + t_{k+q}(u^{(k-1)}_{k-2}-\gamma_k+1) \\
    &= \left(t_{1+q}u^{(k-1)}_0
       +\sum_{j=1}^{k-2}t_{1+j+q}u^{(k-1)}_j\right) \nonumber\\
    &\quad
       +\left(t_{k+q}u^{(k-1)}_{k-2}
       +\sum_{j=1}^{k-2}t_{1+j+q}u^{(k-1)}_{j-1}\right) \nonumber\\
    &\quad
       -\gamma_k\sum_{j=1}^{k-2}t_{1+j+q}u^{(k-2)}_{j-1}
       +(t_{1+q}+t_{k+q})(1-\gamma_k).
\end{align}
Reindex the second and third sums with $j'=j-1$. Then
\begin{align}
    U_{k,q}
    &= \left(\sum_{j=0}^{k-2}t_{1+j+q}u^{(k-1)}_j\right)
       +\left(\sum_{j'=0}^{k-2}t_{2+j'+q}u^{(k-1)}_{j'}\right) \nonumber\\
    &\quad
       -\gamma_k\sum_{j'=0}^{k-3}t_{2+j'+q}u^{(k-2)}_{j'}
       +(t_{1+q}+t_{k+q})(1-\gamma_k) \\
    &= U_{k-1,q}+U_{k-1,q+1}
       -\gamma_k U_{k-2,q+1}
       +(t_{1+q}+t_{k+q})(1-\gamma_k) \\
    &= U_{k-1,q}+U_{k-1,q+1}+t_{1+q}+t_{k+q}
       -\gamma_k\left(U_{k-2,q+1}+t_{1+q}+t_{k+q}\right).
\end{align}
This is eq.~\eqref{eq:U_split_rec}. Since $U_{k,0}=\bracket{\rho_k,u^{(k)}}$, the scalar split Durbin recurrence can be evaluated as
\[
    \gamma_k =
    \frac{t_0+U_{k-1,0}+t_k}
         {t_0+U_{k-2,0}+t_{k-1}},
\]
without forming a direct inner product.

\section{\texorpdfstring{Derivation of the Split Levinson $W$ Recurrence}{Derivation of the Split Levinson W Recurrence}}
\label{app:split_levinson_derivation}

The split Levinson update for $\omega^{(k)}$ is
\begin{align}
    \omega^{(k)}_0=\omega^{(k)}_{k-1}
    &= \omega^{(k-1)}_0-\varphi_k
     = \omega^{(k-1)}_{k-2}-\varphi_k, \\
    \omega^{(k)}_j
    &= \omega^{(k-1)}_j+\omega^{(k-1)}_{j-1}
       -\omega^{(k-2)}_{j-1}
       -\varphi_k u^{(k-2)}_{j-1},
       \qquad 1\le j\le k-2.
\end{align}
For
\[
    W_{k,q}=\sum_{j=0}^{k-1}t_{1+j+q}\omega^{(k)}_j,
\]
substitution gives
\begin{align}
    W_{k,q}
    &= t_{1+q}(\omega^{(k-1)}_0-\varphi_k)
       +\sum_{j=1}^{k-2}t_{1+j+q}\omega^{(k-1)}_j
       +\sum_{j=1}^{k-2}t_{1+j+q}\omega^{(k-1)}_{j-1} \nonumber\\
    &\quad
       -\sum_{j=1}^{k-2}t_{1+j+q}\omega^{(k-2)}_{j-1}
       -\varphi_k\sum_{j=1}^{k-2}t_{1+j+q}u^{(k-2)}_{j-1}
       +t_{k+q}(\omega^{(k-1)}_{k-2}-\varphi_k) \\
    &= \left(t_{1+q}\omega^{(k-1)}_0
       +\sum_{j=1}^{k-2}t_{1+j+q}\omega^{(k-1)}_j\right) \nonumber\\
    &\quad
       +\left(t_{k+q}\omega^{(k-1)}_{k-2}
       +\sum_{j=1}^{k-2}t_{1+j+q}\omega^{(k-1)}_{j-1}\right) \nonumber\\
    &\quad
       -\sum_{j=1}^{k-2}t_{1+j+q}\omega^{(k-2)}_{j-1}
       -\varphi_k\sum_{j=1}^{k-2}t_{1+j+q}u^{(k-2)}_{j-1}
       -\varphi_k(t_{1+q}+t_{k+q}).
\end{align}
Reindexing the shifted terms with $j'=j-1$ yields
\begin{align}
    W_{k,q}
    &= \left(\sum_{j=0}^{k-2}t_{1+j+q}\omega^{(k-1)}_j\right)
       +\left(\sum_{j'=0}^{k-2}t_{2+j'+q}\omega^{(k-1)}_{j'}\right) \nonumber\\
    &\quad
       -\left(\sum_{j'=0}^{k-3}t_{2+j'+q}\omega^{(k-2)}_{j'}\right)
       -\varphi_k\left(\sum_{j'=0}^{k-3}t_{2+j'+q}u^{(k-2)}_{j'}\right)
       -\varphi_k(t_{1+q}+t_{k+q}) \\
    &= W_{k-1,q}+W_{k-1,q+1}-W_{k-2,q+1}
       -\varphi_k\left(U_{k-2,q+1}+t_{1+q}+t_{k+q}\right).
\end{align}
This is eq.~\eqref{eq:W_split_rec}. Therefore the scalar split Levinson recurrence can be evaluated as
\[
    \varphi_k =
    \frac{W_{k-1,0}-W_{k-2,0}-b_k+b_{k-1}}
         {t_0+U_{k-2,0}+t_{k-1}},
\]
again avoiding direct inner products.

\section{\texorpdfstring{Derivation of the Two-Step Split Durbin $U$ Recurrence}{Derivation of the Two-Step Split Durbin U Recurrence}}
\label{app:two_step_durbin_derivation}

For the two-step split Durbin update, write the new level as $k$ and the previous same-parity levels as $k-2$ and $k-4$. The full persymmetric update corresponding to~\eqref{eq:ts_u} is
\begin{align}
    u^{(k)}_0 &= u^{(k-2)}_0+c_k,\\
    u^{(k)}_1 &= u^{(k-2)}_1+c_ku^{(k-2)}_0+1-e_k,\\
    u^{(k)}_i
        &=u^{(k-2)}_i+c_ku^{(k-2)}_{i-1}
          +u^{(k-2)}_{i-2}-e_ku^{(k-4)}_{i-2},
          \qquad 2\le i\le k-3,\\
    u^{(k)}_{k-2}
        &=u^{(k-2)}_{k-4}+c_ku^{(k-2)}_{k-3}+1-e_k,\\
    u^{(k)}_{k-1}
        &=u^{(k-2)}_{k-3}+c_k .
\end{align}
Substituting these cases into the shifted product gives
\begin{align}
    U_{k,q}
    &=t_{1+q}(u^{(k-2)}_0+c_k)
      +t_{2+q}(u^{(k-2)}_1+c_ku^{(k-2)}_0+1-e_k) \nonumber\\
    &\quad
      +\sum_{i=2}^{k-3}t_{1+i+q}
        \left(u^{(k-2)}_i+c_ku^{(k-2)}_{i-1}
              +u^{(k-2)}_{i-2}-e_ku^{(k-4)}_{i-2}\right) \nonumber\\
    &\quad
      +t_{k-1+q}(u^{(k-2)}_{k-4}+c_ku^{(k-2)}_{k-3}+1-e_k)
      +t_{k+q}(u^{(k-2)}_{k-3}+c_k).
\end{align}
Collecting like shifted sums before reindexing,
\begin{align}
    U_{k,q}
    &=\left(t_{1+q}u^{(k-2)}_0
      +t_{2+q}u^{(k-2)}_1
      +\sum_{i=2}^{k-3}t_{1+i+q}u^{(k-2)}_i
      +t_{k+q}u^{(k-2)}_{k-3}\right) \nonumber\\
    &\quad
      +c_k\left(t_{2+q}u^{(k-2)}_0
      +\sum_{i=2}^{k-3}t_{1+i+q}u^{(k-2)}_{i-1}
      +t_{k-1+q}u^{(k-2)}_{k-3}\right) \nonumber\\
    &\quad
      +\left(\sum_{i=2}^{k-3}t_{1+i+q}u^{(k-2)}_{i-2}
      +t_{k-1+q}u^{(k-2)}_{k-4}
      +t_{k+q}u^{(k-2)}_{k-3}\right) \nonumber\\
    &\quad
      -e_k\sum_{i=2}^{k-3}t_{1+i+q}u^{(k-4)}_{i-2}
      +c_k(t_{1+q}+t_{k+q})
      +(1-e_k)(t_{2+q}+t_{k-1+q}).
\end{align}
Reindexing the second, third, and fourth groups with $j=i-1$ and $j=i-2$ yields
\begin{align}
    U_{k,q}
    &=U_{k-2,q}
      +c_k\sum_{j=0}^{k-3}t_{2+j+q}u^{(k-2)}_j
      +\sum_{j=0}^{k-3}t_{3+j+q}u^{(k-2)}_j \nonumber\\
    &\quad
      -e_k\sum_{j=0}^{k-5}t_{3+j+q}u^{(k-4)}_j
      +c_k(t_{1+q}+t_{k+q})
      +(1-e_k)(t_{2+q}+t_{k-1+q}) \\
    &=U_{k-2,q}
      +c_kU_{k-2,q+1}
      +U_{k-2,q+2}
      -e_kU_{k-4,q+2} \nonumber\\
    &\quad
      +c_k(t_{1+q}+t_{k+q})
      +(1-e_k)(t_{2+q}+t_{k-1+q}).
\end{align}
This is eq.~\eqref{eq:ts_U}. The scalar quantities in~\eqref{eq:ts_gd} follow immediately from $U$:
\[
    g_m=t_0+U_{m,0}+t_{m+1},
    \qquad
    d_m=t_1+U_{m,1}+t_{m+2}.
\]
Thus $c_k$ and $e_k$ in~\eqref{eq:ts_coeffs} are computed from the same maintained two-step reduction state, with no direct inner product.

\paragraph{Recovering the direct output}
The shifted recurrence~\eqref{eq:ts_U} supplies the two-step split scalars, but the work-effective Durbin algorithm carries the nonsymmetric Durbin vector $y^{(k)}$ directly. Let $r_j$ be the single-step split denominator ratio and let $\alpha_j$ be the ordinary Durbin reflection coefficient. The single-step relation between them is
\[
    r_j=(1-\alpha_j)(1+\alpha_{j-1}).
\]
Therefore, once $r_j$ and $\alpha_{j-1}$ are known,
\[
    \alpha_j=1-\frac{r_j}{1+\alpha_{j-1}}.
\]
The two-step split coefficients are the product and sum combinations
\[
    e_k=r_{k-1}r_{k-2},
    \qquad
    c_k=2-r_k-r_{k-1}.
\]
Solving these two scalar equations gives exactly~\eqref{eq:ts_ratio_recover}:
\[
    r_{k-1}=\frac{e_k}{r_{k-2}},
    \qquad
    r_k=2-c_k-r_{k-1}.
\]
The vector update is then just two ordinary Durbin steps. First append $\alpha_{k-1}$:
\begin{align}
    z_i &= y^{(k-2)}_i+\alpha_{k-1}y^{(k-2)}_{k-3-i},
    \qquad 0\le i\le k-3,\\
    z_{k-2}&=\alpha_{k-1}.
\end{align}
Then append $\alpha_k$:
\begin{align}
    y^{(k)}_i &= z_i+\alpha_kz_{k-2-i},
    \qquad 0\le i\le k-2,\\
    y^{(k)}_{k-1}&=\alpha_k .
\end{align}
These equations are~\eqref{eq:ts_y_first}--\eqref{eq:ts_y_second}. They add only ordinary vector work on the selected parity chain, while the scalar reductions remain the one-parity two-step quantities derived above.

\section{\texorpdfstring{Derivation of the Centered Two-Step Levinson $H$ Recurrence}{Derivation of the Centered Two-Step Levinson H Recurrence}}
\label{app:two_step_levinson_derivation}

Fix one centered right-hand-side chain $M$. In this appendix only, write
\[
    h^{(k)}=h_M^{(k)},\qquad H_{k,q}=H_{M,k,q},\qquad \lambda_k=\lambda_{M,k},\qquad \ell_k=\ell_{M,k},
\]
so that the derivation follows a single chain without carrying the fixed subscript through every line. The centered system grows from length $k$ to $k+2$ by
\[
    h^{(k+2)}
    =
    \bigl(\lambda_k,\;h^{(k)}+\lambda_ku^{(k)},\;\lambda_k\bigr).
\]
The first row of the new centered Toeplitz system gives the new boundary equation
\begin{align}
    \ell_k
    &=t_0\lambda_k
      +\sum_{i=0}^{k-1}t_{1+i}\left(h^{(k)}_i+\lambda_ku^{(k)}_i\right)
      +t_{k+1}\lambda_k \\
    &=H_{k,0}
      +\lambda_k\left(t_0+U_{k,0}+t_{k+1}\right),
\end{align}
and hence
\[
    \lambda_k=
    \frac{\ell_k-H_{k,0}}
         {t_0+U_{k,0}+t_{k+1}},
\]
which is~\eqref{eq:centered_lambda}. For the shifted reductions,
\begin{align}
    H_{k+2,q}
    &=t_{1+q}\lambda_k
      +\sum_{j=1}^{k}t_{1+j+q}
          \left(h^{(k)}_{j-1}+\lambda_ku^{(k)}_{j-1}\right)
      +t_{k+2+q}\lambda_k \\
    &[i:=j-1] \nonumber\\
    &=t_{1+q}\lambda_k
      +\sum_{i=0}^{k-1}t_{2+i+q}h^{(k)}_i
      +\lambda_k\sum_{i=0}^{k-1}t_{2+i+q}u^{(k)}_i
      +t_{k+2+q}\lambda_k \\
    &=H_{k,q+1}
      +\lambda_kU_{k,q+1}
      +\lambda_k(t_{1+q}+t_{k+2+q}) \\
    &=H_{k,q+1}
      +\lambda_k\left(U_{k,q+1}+t_{1+q}+t_{k+2+q}\right).
\end{align}
This is eq.~\eqref{eq:centered_H_rec}. Since it depends only on the previous same-parity level and a constant number of shifted $q$ values, it has the same linear-span wavefront structure as the two-step Durbin reduction.

\bibliographystyle{elsarticle-num}
\bibliography{references}

\end{document}